\documentclass[12pt]{amsart}
\usepackage{amssymb,latexsym,amsmath,amsthm,enumitem,mathrsfs}

\let\AMScurvearrowright\curvearrowright

\usepackage[margin=1in]{geometry}
\usepackage{amsrefs, amssymb, amsfonts, epsfig, mathtools, fdsymbol, float, graphicx, comment, xcolor, tikz-cd}
\usepackage[all]{xy}

\usepackage{fancyhdr}
\usepackage{xcolor}
\usepackage{bbm}
\usepackage{stmaryrd}
\usepackage{mathrsfs}
\usepackage[hypertexnames=false]{hyperref}

\usepackage{diagbox}
\usepackage{array}

\usetikzlibrary{arrows}
\usetikzlibrary{positioning}

\let\curvearrowright\AMScurvearrowright

\usepackage{cleveref}

\usepackage{needspace}

\title{local stability and direct limits}
\author{Jacob Willis}
\date{}

\theoremstyle{plain}
\newtheorem{thm}{Theorem}[section]
\newtheorem{lem}[thm]{Lemma}
\newtheorem{propn}[thm]{Proposition}

\theoremstyle{definition}
\newtheorem{defn}[thm]{Definition}
\newtheorem{ex}[thm]{Example}

\newtheorem{rmrk}[thm]{Remark}
\newtheorem{qu}[thm]{Question}

\DeclareMathOperator{\GL}{GL}
\DeclareMathOperator{\FGL}{FGL}
\DeclareMathOperator{\Unit}{U}
\DeclareMathOperator{\id}{id}

\DeclareMathOperator{\Sub}{Sub}

\DeclareMathOperator{\Sym}{Sym}
\DeclareMathOperator{\FSym}{FSym}

\DeclareMathOperator{\FAlt}{FAlt}

\DeclareMathOperator{\Tr}{Tr}
\DeclareMathOperator{\op}{op}
\DeclareMathOperator{\normalised}{nor}
\DeclareMathOperator{\Ham}{H}
\DeclareMathOperator{\findex}{f.i.}
\DeclareMathOperator{\AFI}{AFI}
\DeclareMathOperator{\gpfam}{\mathcal{G}}
\DeclareMathOperator{\gpclass}{\mathcal{C}}
\DeclareMathOperator{\constc}{\alpha}
\DeclareMathOperator{\vf}{vf}
\DeclareMathOperator{\flexible}{f}
\DeclareMathOperator{\weak}{w}
\DeclareMathOperator{\rk}{rk}

\newcommand{\edgebaraux}[2]{%
    \mathord{\ooalign{%
        $#1\overline{#2}$\cr
        \hidewidth
        \smash{\raisebox{-0.12pt}{$#1\overline{\phantom{#2}}$}}%
        \hidewidth\cr
    }}%
}

\newcommand{\edgebar}[1]{%
    \mathpalette\edgebaraux{#1}%
}

\begin{document}

\begin{abstract}
Using Bass--Serre theory, we show that every countable group $\Gamma$ that acts on a tree such that every vertex stabiliser is locally finite is locally-permutation-stable, locally-Hilbert--Schmidt-stable, and locally-unnormalized-Schatten-$p$-stable for every $1\leq p \leq \infty$. This class contains all (locally finite)-by-(virtually free) groups, giving many examples of such groups that are not residually finite or MAP, and hence fail to possess the corresponding non-local stability properties. We also show that all such groups $\Gamma$ are UAFI, a property that is weaker than LERF, but equivalent for finitely presented groups. All these results follow from the fact that general local stability properties and the UAFI property are preserved under direct limits. 
\end{abstract}

\maketitle

\section{Introduction}

Throughout, $\Gamma$ denotes a countable group, and $\gpfam=\{(G_i,d_i):i\in I\}$ denotes a family of metric groups. A sequence of maps $(\varphi_j \colon \Gamma \to G_{i_j})$ is called an \emph{almost-homomorphism} of $\Gamma$ if, for all $g, h \in \Gamma$, 
\begin{equation*}
d_{i_j}\bigl(\varphi_j(gh),\varphi_j(g)\varphi_j(h)\bigr) \to 0 \quad \text{as } j \to \infty\text{.}
\end{equation*}
The sequence of maps $(\varphi_j)$ is called a \emph{partial-homomorphism} of $\Gamma$ if, for all $g, h \in \Gamma$, there exists an integer $N$ such that
\begin{equation*}
\varphi_j(gh) = \varphi_j(g)\varphi_j(h) \quad \text{for all } j \ge N\text{.}
\end{equation*}
Considering two sequences of maps $(\varphi_j \colon \Gamma\to G_{i_j})$ and $(\psi_j \colon \Gamma\to G_{i_j})$, we say that $(\varphi_j)$ is \emph{close} to $(\psi_j)$ if, for all $g \in \Gamma$,     
\begin{equation*}
d_{i_j}\bigl(\varphi_j(g),\psi_j(g)\bigr) \to 0 \quad \text{as } j \to \infty\text{.}
\end{equation*}

\begin{defn}[{\cite[Definition 3.3]{fournier2025local}}]
The group $\Gamma$ is \emph{$\gpfam$-stable} if, for every almost-homomor\-phism $(\varphi_j)$ of $\Gamma$, there exists a sequence of homomorphisms $(\psi_j)$ of $\Gamma$ such that $(\varphi_j)$ is close to $(\psi_j)$. The group $\Gamma$ is \emph{locally-$\gpfam$-stable} if, for every almost-homomorphism $(\varphi_j)$ of $\Gamma$, there exists a partial-homomorphism $(\psi_j)$ of $\Gamma$ such that $(\varphi_j)$ is close to $(\psi_j)$. 
\end{defn}

It is clear that $\gpfam$-stability implies local-$\gpfam$-stability. If $\Gamma$ is finitely presented, then every partial-homomorphism agrees pointwise eventually with a sequence of homomorphisms, and so $\gpfam$-stability is equivalent to local-$\gpfam$-stability \cite[Lemmas 2.22 and 3.11]{fournier2025local}.

Stability properties using many different families $\gpfam$ have been studied. Notable examples include permutation-stability (\Cref{ex_perm_def}), Hilbert--Schmidt-stability (\Cref{ex_nor_def}), and unnormalized-Schatten-$p$-stability for $1 \leq p \leq \infty$ (\Cref{ex_un_def}). The cases $p=2$ and $p=\infty$ are known as Frobenius-stability and operator-norm-stability (or matricial-stability) respectively. Hilbert--Schmidt-stability is equivalent to normalized-Schatten-$p$-stability for $1\leq p < \infty$ (\Cref{ex_nor_def}).

Bradford introduced local permutation stability in \cite{bradford2024local}, and exhibited groups that are locally-permuta\-tion-stable but not permutation-stable. Fournier-Facio, Gerasimova, and Spaas subsequently developed a general framework for local stability in \cite{fournier2025local}, and constructed groups that are locally-Hilbert--Schmidt-stable but not Hilbert--Schmidt-stable. We will identify a class of groups satisfying these and further local stability properties.   

\begin{thm} \label[theorem]{main_action}
Suppose the group $\Gamma$ acts on a tree such that every vertex stabiliser is locally finite. Then $\Gamma$ is
\begin{itemize}
\item[\textup{(i)}] locally-permutation-stable;
\item[\textup{(ii)}] locally-Hilbert--Schmidt-stable;
\item[\textup{(iii)}] locally-unnormalized-Schatten-$p$-stable for every $1\leq p \leq \infty$.
\end{itemize}
\end{thm}

In \Cref{main_action}, $\Gamma$ could also be characterised as the fundamental group of a graph of groups with locally finite vertex groups. This class contains all (locally finite)-by-(virtually free) groups. Examples of such groups that are not residually finite or MAP (defined in \Cref{map_rf}) are described in Examples \ref{wr_ex}, \ref{sym_ex}, and \ref{gl_ex}. This gives many examples of groups that satisfy all the local stability properties in \Cref{main_action} without satisfying the corresponding non-local stability properties. In particular, \Cref{wr_ex} proves Conjecture 6.2 of \cite{bradford2024local}. The main tool used to prove \Cref{main_action} is the following Lemma. 

\begin{lem} \label[lemma]{main_dirlim}
Suppose $\Gamma$ is isomorphic to a direct limit of locally-$\mathcal{G}$-stable groups. Then $\Gamma$ is locally-$\mathcal{G}$-stable.    
\end{lem}

It is known that finitely generated virtually free groups satisfy all the corresponding non-local stability properties in \Cref{main_action} (see \cite[Theorem A]{lazarovich2023virtually}, \cite{GerasimovaShchepin2024}, and \cite[Lemma 2.19]{glebe2023frobenius}). We will use Bass--Serre theory to show that every group $\Gamma$ satisfying the hypotheses of \Cref{main_action} is isomorphic to a direct limit of virtually free groups (\Cref{action_dirlim_vf}), and then apply \Cref{main_dirlim} to prove \Cref{main_action}.    

There are a priori weaker notions of stability, such as very-flexible-$\gpfam$-stability (\Cref{def_ver_flex}). In \cite{jw2026} a characterisation of very-flexible-permutation-stability for amenable groups was given in terms of invariant random subgroups. There it was shown that not every amenable residually finite group is very-flexibly-permutation-stable, and not every amenable LEF (defined in \Cref{ex_LEF_def}) group is very-flexibly-locally-permutation-stable (unlike Hilbert--Schmidt-stability; see \cite[Corollary 6.6]{EckhardtShulman2023} and \cite[Theorem 4.16]{fournier2025local}). However, it was shown that every finitely generated amenable LERF (defined in \Cref{section_UAFI}) group is very-flexibly-permutation-stable, and every finitely generated amenable UAFI (\Cref{def_UAFI}) group is very-flexibly-locally-permutation-stable. We will improve this to the countable case using a variant of \Cref{main_dirlim} for these other notions of stability (see \Cref{direct_lim}).

\begin{thm} \label[theorem]{main_countable}
Every countable amenable UAFI group is very-flexibly-locally-permutation-stable.
\end{thm}

All residually finite groups are LEF, and the converse holds for finitely presented groups. Similarly, all LERF groups are UAFI, and the converse holds for finitely presented groups. Moreover, every LERF group is residually finite, while every UAFI group is LEF. These implications are summarised in the following diagram, where $\mathrm{RF}$ denotes residual finiteness and an arrow labelled $\mathrm{f.p.}$ holds under the additional assumption that the group is finitely presented.

\[
\begin{tikzcd}[
    row sep=3.5em,
    column sep=5em
]
\mathrm{LERF}
    \arrow[r, Rightarrow, shift left=0.8ex]
    \arrow[d, Rightarrow]
&
\mathrm{UAFI}
    \arrow[l, Rightarrow, shift left=0.8ex, "\mathrm{f.p.}"]
    \arrow[d, Rightarrow]
\\
\mathrm{RF}
    \arrow[r, Rightarrow, shift left=0.8ex]
&
\mathrm{LEF}
    \arrow[l, Rightarrow, shift left=0.8ex, "\mathrm{f.p.}"]
\end{tikzcd}
\]

Since the UAFI property is less familiar, in \Cref{section_UAFI} we discuss some of its basic properties and explain its connections with permutational wreath products (see Propositions \ref{prop_cor_og} and \ref{prop_cor_UAFI}) and LEF actions (see \Cref{def_lef_ac} and \Cref{prop_lef_ac_UAFI}). To give examples of UAFI groups we will use the following Theorem.

\begin{thm} \label[theorem]{main_UAFI}
Suppose the group $\Gamma$ acts on a tree such that every vertex stabiliser is locally finite. Then $\Gamma$ is UAFI.
\end{thm}

\Cref{main_UAFI} provides the first examples of UAFI groups that are not residually finite (\Cref{ex_UAFI}). In the amenable setting, it applies in particular to (locally finite)-by-(virtually cyclic) groups, yielding amenable UAFI groups that are not residually finite. The proof of \Cref{main_UAFI} uses the fact that the class of UAFI groups is closed under direct limits (compare with \Cref{main_dirlim}).

\begin{lem} \label[lemma]{main_dirlim_UAFI}
Suppose $\Gamma$ is isomorphic to a direct limit of UAFI groups. Then $\Gamma$ is UAFI.    
\end{lem}     

It is known that virtually free groups are LERF. As previously stated, every group $\Gamma$ satisfying the hypotheses of \Cref{main_UAFI} will be shown to be isomorphic to a direct limit of virtually free groups (\Cref{action_dirlim_vf}). Applying \Cref{main_dirlim_UAFI} thus proves \Cref{main_UAFI}.

\subsection{Acknowledgements}

Many thanks to Henry Bradford who has given me useful feedback throughout the production of this paper. 

\section{Stability properties}

Recall that a metric group is a pair $(G,d)$, where $G$ is a group and $d$ is
a bi-invariant metric on $G$. Let us define the families of metric groups we will be using.

\begin{ex} \label[example]{ex_perm_def}
Let $\mathcal{S}= \{(\Sym(n),\ d_{\Ham , n}) : n \in \mathbb{N}\}$ be the family of metric groups where $\Sym(n)$ denotes the symmetric group of degree $n$ and $d_{\Ham , n}$ denotes the corresponding normalized Hamming metric, defined by 
\begin{equation*}
d_{\Ham , n}(\sigma,\tau) =  \frac{1}{n}\lvert\{i\in \{1, \ldots , n \}:\sigma(i)\neq\tau(i)\}\rvert  \quad \text{for } \sigma, \tau \in \Sym(n)\text{.} 
\end{equation*}
The property $\mathcal{S}$-stability is known as \emph{permutation-stability}. 
\end{ex}

For $1\leq p<\infty$ the unnormalized and normalized Schatten $p$-norms are respectively defined by 
\begin{equation*}
\lVert A\rVert_p = \left(\Tr\bigl((A^*A)^{p/2}\bigr) \right)^{1/p} \quad \text{and} \quad 
\lVert A\rVert_{p,n} = \left(\frac{1}{n}\Tr\bigl((A^*A)^{p/2}\bigr)\right)^{1/p} \quad \text{for } 
A \in  M_n(\mathbb{C})\text{.}
\end{equation*}
These norms satisfy the relation 
\begin{equation*}
\lVert A\rVert_{p,n}=n^{-1/p}\lVert A\rVert_p \text{.}
\end{equation*}
The (unnormalized and normalized) Schatten $\infty$-norm is defined to be the operator norm
\begin{equation*}
\lVert A\rVert_\infty = \lVert A\rVert_{\infty,n}=\lVert A\rVert_{\op} = \sup \{ \lVert Av \rVert : \lVert v \rVert \leq1,\ v \in \mathbb{C}^n\} \quad \text{for } 
A \in  M_n(\mathbb{C})\text{,}
\end{equation*}
where $ \lVert \cdot \rVert$ denotes the Euclidean norm. 

\begin{ex} \label[example]{ex_nor_def}   
Let $\mathcal{U}_p^{\normalised}= \{ (\Unit (n),\ d_{p,n}^{\normalised}) : n \in \mathbb{N} \}$ be the family of metric groups where $\Unit(n)$ denotes the unitary group of degree $n$ and $d_{p,n}^{\normalised}$ denotes the corresponding metric induced by the normalized Schatten $p$-norm. Let $1\leq p<q<\infty$. For all $A \in M_n(\mathbb{C})$ the following inequality holds
\begin{equation*}
\lVert A\rVert_{p,n} \leq \lVert A\rVert_{q,n} \leq \lVert A\rVert_{\infty}^{(q-p)/q}\lVert A\rVert_{p,n}^{p/q}\text{.}
\end{equation*}  
For $U_n,V_n \in \Unit(n)$, note that $\lVert U_n-V_n \rVert_{\infty} \leq \lVert U_n \rVert_{\infty} + \lVert V_n \rVert_{\infty}=2$. Hence, for any sequence $(U_n-V_n)$, with $U_n,V_n \in \Unit(n)$,
\begin{equation*}
\lVert U_n-V_n\rVert_{p,n} \xrightarrow[n \to \infty]{} 0 \quad \text{if and only if} \quad
\lVert U_n-V_n\rVert_{q,n} \xrightarrow[n \to \infty]{} 0\text{.}
\end{equation*}
Therefore, $\mathcal{U}_p^{\normalised}$-stability is equivalent to $\mathcal{U}_q^{\normalised}$-stability for all $1\leq p<q<\infty$. The property $\mathcal{U}_2^{\normalised}$-stability is known as \emph{Hilbert--Schmidt-stability}.   
\end{ex}

\begin{ex} \label[example]{ex_un_def}  
Let $\mathcal{U}_p= \{ (\Unit (n),\ d_{p,n}) : n \in \mathbb{N} \}$ be the family of metric groups where the unitary groups $\Unit(n)$ are paired with the metrics $d_{p,n}$ induced by the unnormalized Schatten $p$-norm. The property $\mathcal{U}_p$-stability is known as \emph{unnormalized-Schatten-$p$-stability}. The cases where $p=2$ and $p= \infty$, that is $\mathcal{U}_2$-stability and $\mathcal{U}_{\infty}$-stability, are known as \emph{Frobenius-stability} and \emph{operator-norm-stability} (or sometimes \emph{matricial-stability}), respectively. As previously noted, $\mathcal{U}_{\infty}$-stability coincides with $\mathcal{U}_{\infty}^{\normalised}$-stability.     
\end{ex}

\begin{ex}\label[example]{rank-metric}
Let $K$ be a field, and let $\gpfam_K=  \{(\GL_n(K),d_{\rk,n}) : n\in\mathbb N\}$ be the family of metric groups where each general linear group $\GL_n(K)$ is equipped with the normalized rank metric
\begin{equation*}
d_{\rk,n}(A,B)= \frac{1}{n}\operatorname{rank}(A-B) \quad \text{for } A,B\in\GL_n(K)\text{.}
\end{equation*}
This metric is bi-invariant, since multiplication on either side by an invertible matrix preserves rank. We will refer to $\gpfam_K$-stability as \emph{$K$-rank-stability}.
\end{ex}

\begin{ex}\label[example]{ex_weak_sofic_stab} 
Let $\gpfam_W$ be the  family of all finite groups equipped with bi-invariant metrics of diameter one. We will refer to $\gpfam_W$-stability as \emph{finite-stability}. 
\end{ex}

More flexible versions of stability can be defined for certain families of metric groups. A general framework was given in \cite[Section 2]{fournier2025local} which we will use.

\begin{defn}[{\cite[Definition 2.2]{fournier2025local}}]
A \emph{directed sequence of metric groups} consists of a sequence 
\begin{equation*}
\gpfam = \bigl((G_n,d_n)\bigr)_{n \in \mathbb{N}}
\end{equation*}
of metric groups together with the following data:
\begin{itemize}
\item[\textup{(i)}]  For every $n\leq m$, an injective homomorphism $\iota_{n,m}\colon G_n\to G_m$ such that $\iota_{n,n}=\id_{G_n}$ and $ \iota_{m,\ell}\circ\iota_{n,m}=\iota_{n,\ell}$ whenever $n \leq m \leq \ell$; 
\item[\textup{(ii)}] For every $n \geq 1$, a function 
\begin{equation*}
D_n \colon G_n \times \bigsqcup_{m \geq n} G_m \to \mathbb{R}_{\geq 0}
\end{equation*}
such that $D_n \vert_{G_n \times G_n}=d_n$ and $D_n(g, \iota_{m, \ell}(h)) = D_n(g, h)$ for all $\ell \geq m \geq n$ and all $g \in G_n, h \in G_m$. 
\end{itemize}
\end{defn}

Suppose $\mathcal{G}$ is a directed sequence of metric groups. Let $(\varphi_j\colon\Gamma\to G_{n_j})$ and $(\psi_j\colon\Gamma\to G_{m_j})$ be sequences of maps such that $m_j \geq n_j$ for all $j \in \mathbb{N}$. We say that $(\varphi_j)$ is \emph{very-flexibly-close} to $(\psi_j)$ if  
\begin{equation*}
D_{n_j}\bigl(\varphi_j(g),\psi_j(g)\bigr) \to 0 \quad \text{as } j \rightarrow \infty\text{.}
\end{equation*}

Note that, for $(\varphi_j)$ to be close to $(\psi_j)$, the maps $\varphi_j$ and $\psi_j$ must have the same codomain for each $j$. This is not required for $(\varphi_j)$ to be very-flexibly-close to $(\psi_j)$. 

\begin{defn} \label[definition]{def_ver_flex}
Let $\mathcal{G}$ be a directed sequence of metric groups. The group $\Gamma$ is \emph{very-flexibly-$\gpfam$-stable} ($\vf$-$\gpfam$-stable) (resp. \emph{very-flexibly-locally-$\gpfam$-stable} ($\vf$-locally-$\gpfam$-stable)) if, for every almost-homomorphism $(\varphi_j)$ of $\Gamma$, there exists a sequence of homomorphisms (resp. partial-homomorphism) $(\psi_j)$ of $\Gamma$ such that $(\varphi_j)$ is very-flexibly-close to $(\psi_j)$. 
\end{defn}

\begin{ex}\label[example]{vf_for_S}
The family $\mathcal{S}= \{(\Sym(n),\ d_{\Ham , n}) : n \in \mathbb{N}\}$ forms a directed sequence of metric groups with the following data:
\begin{itemize}
\item[\textup{(i)}] For every $m\geq n$, let the injective homomorphism $\iota_{n,m}\colon\Sym(n)\to\Sym(m)$ be defined by  
\begin{equation*}
\iota_{n,m}(\sigma)(i)=
\begin{cases}
\sigma(i),&1\leq i\leq n,\\
i,&n<i\leq m 
\end{cases} \quad \text{for } \sigma \in \Sym(n)\text{.}
\end{equation*}
\item[\textup{(ii)}] For every $n \geq 1$ define the function $D_{\Ham , n}(\sigma,\tau) =  \frac{1}{n}\lvert\{i\in \{1, \ldots , n \}:\sigma(i)\neq\tau(i)\}\rvert$ for $\sigma \in \Sym(n)$ and $\tau \in \Sym(m)$ with $m \geq n$. 
\end{itemize}
\end{ex}

\begin{ex} \label[example]{ex_nor_def_vf}
The family $\mathcal{U}_p^{\normalised}= \{ (\Unit (n),\ d_{p,n}^{\normalised}) : n \in \mathbb{N} \}$ forms a directed sequence of metric groups with the following data: 
\begin{itemize}
\item[\textup{(i)}] For every $m\geq n$, let the injective homomorphism $\iota_{n,m}\colon\Unit(n)\to \Unit(m)$ be defined by 
\begin{equation*}
\iota_{n,m}(U)=U\oplus \textup{I}_{m-n} \quad \text{for } U \in \Unit(n)\text{.}  
\end{equation*}
\item[\textup{(ii)}] For every $n \geq 1$ define the function $D_{p,n}^{\normalised}(U,V)= \left\lVert U-P_{n,m}VP_{n,m}^*\right\rVert_{p,n}$ for $U\in\Unit(n)$ and $V\in\Unit(m)$ with $m\geq n$ where $P_{n,m}\colon\mathbb{C}^m \twoheadrightarrow \mathbb{C}^n$ denotes the projection onto the first $n$ coordinates.
\end{itemize}
Since $\lVert P_{n,m}VP_{n,m}^*\rVert_{\infty} \leq 1$, the same reasoning as in \Cref{ex_nor_def} shows that $\vf$-$\mathcal{U}_p^{\normalised}$-stability is equivalent to $\vf$-$\mathcal{U}_q^{\normalised}$-stability for all $1\leq p<q<\infty$.
\end{ex}

\begin{ex}\label[example]{vf_for_U}
The family $\mathcal{U}_p= \{ (\Unit (n),\ d_{p,n}) : n \in \mathbb{N} \}$ forms a directed sequence of metric groups with the same injective functions as in \Cref{ex_nor_def_vf} but with functions $D_{p,n}(U,V)= \left\lVert U-P_{n,m}VP_{n,m}^*\right\rVert_p$. 
\end{ex}

\begin{rmrk}
The choices of the functions $D_n$ used to define the directed sequences of metric groups in Examples \ref{vf_for_S}, \ref{ex_nor_def_vf}, and \ref{vf_for_U} are standard (see, for instance, \cite[Examples 2.3 and 2.4]{fournier2025local}). Note, however, that other choices of $D_n$ may give rise to different notions of $\vf$-$\gpfam$-stability for the same underlying family
of metric groups.
\end{rmrk}

It is clear that $\gpfam$-stability implies $\vf$-$\gpfam$-stability, and that local-$\gpfam$-stability implies $\vf$-local-$\gpfam$-stability. Between stability and its very flexible notion, a range of stability properties can be defined. Let $\gpfam$ be a directed sequence of metric groups and let $\constc \in [0,1]$ be a constant. Let $(\varphi_j\colon\Gamma\to G_{n_j})$ and $(\psi_j\colon\Gamma\to G_{m_j})$ be sequences of maps such that $m_j \geq n_j$ for all $j \in \mathbb{N}$. We say that $(\varphi_j)$ is \emph{$\constc$-flexibly-close} to $(\psi_j)$ if $(\varphi_j)$ is very-flexibly-close to $(\psi_j)$ and  
\begin{equation*}
\limsup_{j \rightarrow \infty} \left(\frac{n_j}{m_j} \right)\in [\constc,1] \text{.}
\end{equation*}  

\begin{defn}
Let $\mathcal{G}$ be a directed sequence of metric groups and let $\constc \in [0,1]$ be a constant. The group $\Gamma$ is \emph{$\constc$-flexibly-$\gpfam$-stable} ($\constc$-$\gpfam$-stable) (resp. \emph{$\constc$-flexibly-locally-$\gpfam$-stable} ($\constc$-locally-$\gpfam$-stable)) if, for every almost-homomorphism $(\varphi_j)$ of $\Gamma$, there exists a sequence of homomorphisms (resp. partial-homomorphism) $(\psi_j)$ of $\Gamma$ such that $(\varphi_j)$ is $\constc$-flexibly-close to $(\psi_j)$. 
\end{defn}

It is clear that $0$-$\gpfam$-stability is equivalent to very-flexible-$\gpfam$-stability. The property of being $1$-$\gpfam$-stable is simply called \emph{flexibly-$\gpfam$-stable} ($\flexible$-$\gpfam$-stable). The equivalent local versions are named with the same convention. 

\begin{lem}
A group $\Gamma$ is $\flexible$-$\gpfam$-stable (resp. $\flexible$-locally-$\gpfam$-stable) if and only if for every almost-homomorphism $(\varphi_j\colon\Gamma\to G_{n_j})$ of $\Gamma$, there exists a sequence of homomorphisms (resp. partial-homomorphism) $(\psi_j\colon\Gamma\to G_{m_j})$ of $\Gamma$ such that $(\varphi_j)$ is very-flexibly-close to $(\psi_j)$ and 
\begin{equation*}
 \frac{n_j}{m_j} \rightarrow 1 \quad \text{as } j \rightarrow \infty\text{.}
\end{equation*}
\end{lem}
\begin{proof}
Suppose that $\Gamma$ is $\flexible$-$\gpfam$-stable, and fix an almost-homomorphism $(\varphi_j\colon \Gamma\to G_{n_j})$. Choose a nested exhaustive sequence $(F_r)$ of finite subsets of $\Gamma$. For each $r$, we claim that every sufficiently large $j$ admits an integer $m\geq n_j$ and a homomorphism $\psi\colon \Gamma\to G_m$ such that
\begin{equation} \label{equ_start}
 \frac{n_j}{m}>1-\frac{1}{r}
    \quad\text{and}\quad
    D_{n_j}\bigl(\varphi_j(g),\psi(g)\bigr)<\frac{1}{r}
    \quad\text{for every }g\in F_r\text{.}
\end{equation}
Otherwise, for some fixed $r$, choose a subsequence $(\varphi_{j_k})$ consisting entirely of indices where this fails. Since $(\varphi_{j_k})$ is an almost-homomorphism, $\flexible$-$\gpfam$-stability provides a sequence of homomorphisms to which it is $1$-flexibly-close.  Consequently, there is eventually some homomorphism in this sequence that satisfies equation (\ref{equ_start}), contradicting the choice of such a subsequence.

For each $r$, choose an integer $N_r$ such that equation (\ref{equ_start}) holds whenever $j\geq N_r$, with $(N_r)$ strictly increasing. For $N_r\leq j<N_{r+1}$, choose an integer $m_j\geq n_j$ and a
homomorphism $\psi_j\colon \Gamma\to G_{m_j}$ satisfying equation (\ref{equ_start}), and arbitrary for $j < N_1$. These choices give a sequence $(\psi_j)$ such that $(\varphi_j)$ is
very-flexibly-close to $(\psi_j)$ and
\begin{equation*}
\frac{n_j}{m_j}\longrightarrow 1
    \quad\text{as }j\to\infty\text{.}
\end{equation*}
The reverse direction is trivial. The local case is completely analogous.  
\end{proof}

See \cite{jw2026} for connections between $\constc$-permutation-stability (and its local variant) and the invariant random subgroups of a finitely generated group. Another notion of stability, which we will now define, considers only certain almost-homomorphisms. For a family of metric groups $\gpfam$, a sequence of maps $(\varphi_j \colon \Gamma \to G_{i_j})$ is called \emph{separating} if, for all $g\in\Gamma \smallsetminus \{1_{\Gamma}\}$,
\begin{equation*}
\liminf_{j\to\infty}d_{i_j}\bigl(\varphi_j(g),1_{G_{i_j}}\bigr)>0\text{.}
\end{equation*}

\begin{defn}
The group $\Gamma$ is \emph{weakly-$\gpfam$-stable} ($\weak$-$\gpfam$-stable) (resp. \emph{weakly-locally-$\gpfam$-stable} ($\weak$-locally-$\gpfam$-stable)) if, for every separating almost-homomorphism $(\varphi_j)$ of $\Gamma$, there exists a sequence of homomorphisms (resp. partial-homomorphism) $(\psi_j)$ of $\Gamma$ such that $(\varphi_j)$ is close to $(\psi_j)$. Similarly, $\Gamma$ is \emph{weakly-$\constc$-flexibly-$\gpfam$-stable} ($\weak$-$\constc$-$\gpfam$-stable) (resp. \emph{weakly-$\constc$-flexibly-locally-$\gpfam$-stable} ($\weak$-$\constc$-locally-$\gpfam$-stable)) if ``close'' is replaced with ``$\alpha$-flexibly-close''.  
\end{defn}

Note that for finitely presented groups, each of the above stability properties is equivalent to its local counterpart. Indeed, by \cite[Lemma 2.22]{fournier2025local}, every partial-homomorphism agrees pointwise eventually with a sequence of homomorphisms with the same respective codomains.

\subsection{Approximable groups} We now recall a form of approximation by metric groups and examine its relationship with stability.

\begin{defn}
The group $\Gamma$ is \emph{$\gpfam$-approximable} if there exists a separating almost-hom\-omorphism $(\varphi_j\colon\Gamma\to G_{i_j})$. 
\end{defn}

\begin{ex}\label[example]{approx-examples} We recall the standard terminology for groups approximable by the metric families we have introduced. 

\begin{itemize}
\item[\textup{(i)}] A group that is $\mathcal{S}$-approximable is known as \emph{sofic} \cite[Theorem 3.5]{Pestov2008}.
\item[\textup{(ii)}] A group that is $\mathcal{U}_2^{\normalised}$-approximable is known as \emph{hyperlinear} \cite[Theorem 3.6]{Pestov2008}.   
\item[\textup{(iii)}] A group that is $\mathcal{U}_{\infty}$-approximable is known as \emph{MF} \cite[Definition 2.7]{CarrionDadarlatEckhardt2013}.
\item[\textup{(iv)}] A group that is $\gpfam_K$-approximable is known as \emph{$K$-linear sofic} \cite[Definition 3.15]{alekseev2026sofic}.
\item[\textup{(v)}] A group that is $\gpfam_W$-approximable is known as \emph{weakly sofic} \cite[Definition 3.25]{alekseev2026sofic}. 
\end{itemize}
\end{ex}

Non-$\mathcal{U}_p$-approximable groups are known to exist for every $1\leq p<\infty$: the case $p=2$ was established in \cite{DCGLT20}, then the range $1<p<\infty$ in \cite{LO20}, and lastly the remaining case $p=1$ in \cite{BDL26}. Non-sofic groups were constructed in \cite{OpenAI26}; see also \cite{FFF26}. Examples of non-hyperlinear groups and non-MF groups have been constructed in \cite[Corollary C]{ALT2026} and \cite[Theorem 4.3]{Eckhardt2026p2}, respectively. For every field $K$ of positive characteristic, non-$K$-linear-sofic groups have been constructed in \cite[Corollary 7.13(c)]{MghirbiDouglas2026}.

\begin{defn} \label[definition]{def_residual}
Let $\gpclass$ be a class of groups. 
\begin{itemize}
\item[\textup{(i)}] A group $\Gamma$ is \emph{residually-$\gpclass$} if for all $g\in\Gamma \smallsetminus \{1_{\Gamma}\}$ there exist a group $G \in \gpclass$ and a surjective homomorphism $\varphi \colon \Gamma \twoheadrightarrow G$ such that $\varphi(g) \neq 1_G$.
\item[\textup{(ii)}] A group $\Gamma$ is \emph{fully-residually-$\gpclass$} if for every finite subset $B \subseteq \Gamma$ there exist a group $G \in \gpclass$ and a surjective homomorphism $\varphi \colon \Gamma \twoheadrightarrow G$ such that $\varphi \vert_B$ is injective.  
\end{itemize}
\end{defn}

Let $\Sub(\gpclass)$ denote the class of all subgroups of groups in $\gpclass$. If $\Sub(\gpclass) = \gpclass$, the surjectivity requirement in \Cref{def_residual} may be dropped. If, in addition, $\gpclass$ is closed under finite direct products, then a group is residually-$\gpclass$ if and only if it is fully-residually-$\gpclass$.         

\begin{ex}
Let $\gpclass = \{ \Sym(n) : n \in \mathbb{N}\}$. By Cayley's theorem, $\Sub(\gpclass)$ is precisely the class of finite groups. Since finite groups are closed under finite direct products, a group is residually finite if and only if it is fully-residually-$\Sub(\gpclass)$.
\end{ex}

\begin{ex} \label[example]{map_rf}
Let $\gpclass = \{ \Unit(n) : n \in \mathbb{N} \}$. Recall that a group that is residually-$\Sub(\gpclass)$ is known as \emph{maximally almost periodic} (MAP). Since finite-dimensional unitary representations are closed under finite direct sums, this is also equivalent to being fully-residually-$\Sub(\mathcal{C})$. Every residually finite group is MAP since finite symmetric groups can be embedded into finite-dimensional unitary groups. Conversely, if a group $\Gamma$ is
finitely generated and MAP, then the image of every finite-dimensional unitary representation of $\Gamma$ is a finitely generated linear group and is therefore residually finite by Mal'cev's Theorem \cite{Malcev1940}. Consequently, a finitely generated group is residually finite if and only if it is MAP.
\end{ex}

\begin{ex}
Let $K$ be a field and $\gpclass =\{\GL_n(K):n\in\mathbb N\}$. A group that is residually-$\Sub(\gpclass)$ is known as \emph{residually linear over $K$} \cite[Definition 2.1]{ChoulliDraouiMouanis2024}. Since finite-dimensional $K$-representations are closed under finite direct sums, this is also equivalent to being fully-residually-$\Sub(\mathcal{C})$. Every residually finite group is residually linear over $K$, since the left regular representation of each finite quotient is faithful over $K$. As in \Cref{map_rf}, the converse holds for finitely generated groups by Mal'cev's theorem \cite{Malcev1940}.
\end{ex}

\begin{defn}
Let $\gpclass$ be a class of groups. A group $\Gamma$ is \emph{locally embeddable into $\gpclass$} (LE-$\gpclass$) if for every finite subset $F \subseteq \Gamma$ there exist a group $G \in \gpclass$ and a map $\varphi \colon \Gamma \to G$ such that $\varphi \vert_F$ is injective and, for all $g, h \in F$, if $gh \in F$ then  $\varphi(gh) = \varphi(g)\varphi(h)$. We call the map $\varphi$ a \emph{local embedding} of $F$. 
\end{defn}

\begin{ex} \label[example]{ex_LEF_def}
When $\gpclass$ is the class of finite groups, a group that is LE-$\gpclass$ is known as \emph{locally embeddable into finite groups} (LEF). Suppose $K$ is any field and $\gpclass$ is equal to any one of the three families  
\begin{equation*}
    \{\Sym(n):n\in\mathbb N\}\text{,}\qquad
    \{\Unit(n):n\in\mathbb N\}\text{,}\qquad
    \{\GL_n(K):n\in\mathbb N\}\text{.}
\end{equation*}
Then being LE-$\gpclass$ is equivalent to being LEF. Indeed, every finite group embeds in a finite symmetric group via its left regular action. The corresponding permutation matrices are unitary over $\mathbb C$ and invertible over $K$. Conversely, let $F$ be a finite subset of a group $\Gamma$, and suppose that $F$ has a local embedding into a group in one of these families. In the symmetric group case, the target is already finite. In either matrix group case, the image of $F$ generates a finitely generated linear group, which is residually finite by Mal'cev's theorem \cite{Malcev1940}. We may therefore choose a finite quotient map that is injective on the image of $F$. Composing the local embedding with this map gives a local embedding of $F$ into a finite group.
\end{ex}

\begin{rmrk}\label[remark]{LEF-gives-approx}
Every LEF group $\Gamma$ is $\gpfam$-approximable for each of the metric families in \Cref{approx-examples}. Indeed, choose an increasing sequence of finite subsets $1_\Gamma\in F_1\subseteq F_2\subseteq\ldots$ whose union is $\Gamma$, and local embeddings $\phi_n\colon\Gamma\to Q_n$ of $F_n$ into finite groups. Composing each $\phi_n$ with the left regular action of $Q_n$ gives a separating partial-homomorphism into finite symmetric groups. Thus $\Gamma$ is sofic and hence weakly sofic. The corresponding permutation matrices give separating partial-homomorphisms for the remaining cases.  
\end{rmrk}

The following Proposition gives a general formulation of standard implications relating stability and metric approximations to residual properties and local embeddability. For example, see \cite[Lemma 2.15]{bradford2024local} and \cite[Lemma 3.12]{fournier2025local}.

\begin{propn} \label[proposition]{approx+vfs}
Let $\gpfam=\{(G_i,d_i):i\in I\}$ be a family of metric groups and $\gpclass$ a class of groups such that $G_i \in \gpclass$ for all $i \in I$. Suppose $\Gamma$ is $\gpfam$-approximable.
\begin{itemize}
\item[\textup{(i)}] If $\Gamma$ is $\weak$-$\gpfam$-stable then $\Gamma$ is fully-residually-$\Sub(\gpclass)$.  
\item[\textup{(ii)}] If $\Gamma$ is $\weak$-locally-$\gpfam$-stable then $\Gamma$ is LE-$\gpclass$.
\end{itemize}
Now let $\gpfam=\{(G_n,d_n):n\in \mathbb{N}\}$ be a directed sequence of metric groups and $\gpclass$ a class of groups such that $G_n \in \gpclass$ for all $n \in \mathbb{N}$. Suppose $\Gamma$ is $\gpfam$-approximable.
\begin{itemize}
\item[\textup{(iii)}] If $\Gamma$ is $\weak$-$\vf$-$\gpfam$-stable then $\Gamma$ is fully-residually-$\Sub(\gpclass)$.  
\item[\textup{(iv)}] If $\Gamma$ is $\weak$-$\vf$-locally-$\gpfam$-stable then $\Gamma$ is LE-$\gpclass$.
\end{itemize}
\end{propn}
\begin{proof}
Suppose that $\gpfam=\{(G_n,d_n):n\in \mathbb{N}\}$ is a directed sequence of metric groups. Since $\Gamma$ is $\gpfam$-approximable, there exists a separating almost-homomorphism $(\varphi_j \colon \Gamma \to G_{n_j})$.

We will first prove part \textup{(iii)}, and assume $\Gamma$ is $\weak$-$\vf$-$\gpfam$-stable. Then there exists a sequence of homomorphisms $(\psi_j\colon\Gamma\to G_{m_j})$ such that $(\varphi_j)$ is very-flexibly-close to $(\psi_j)$. For every $g \in \Gamma\smallsetminus \{ 1_\Gamma \}$, we claim that $\psi_j(g)\neq 1_{G_{m_j}}$ for all sufficiently large $j$. Otherwise, the set $J=\{ j\in\mathbb{N} : \psi_j(g)=1_{G_{m_j}}\}$ would be infinite. For every $j\in J$,    
\begin{equation*}
d_{n_j}\bigl(\varphi_j(g),1_{G_{n_j}}\bigr) = D_{n_j}\bigl(\varphi_j(g),1_{G_{m_j}}\bigr) = \underbrace{D_{n_j}\bigl(\varphi_j(g),\psi_j(g)\bigr)}_{\to 0 \text{ as } j \to \infty}\text{.}
\end{equation*}
Therefore, $J$ being infinite would contradict the fact that $(\varphi_j)$ is separating. Hence, for every finite set $F\subseteq\Gamma$, the restriction $\psi_j\vert_F$ is injective for all sufficiently large $j$. Regarding $\psi_j$ as an epimorphism onto its image $\psi_j(\Gamma)\leq G_{m_j}$, we conclude that $\Gamma$ is fully-residually-$\Sub(\gpclass)$. 

Now let us prove part \textup{(iv)}, and assume $\Gamma$ is $\weak$-$\vf$-locally-$\gpfam$-stable. Then the same argument gives a partial-homomorphism $(\psi_j\colon\Gamma\to G_{m_j})$ such that every $g \in \Gamma\smallsetminus \{ 1_\Gamma \}$ satisfies $\psi_j(g)\neq 1_{G_{m_j}}$ for all sufficiently large $j$. Let $F \subseteq \Gamma$ be a finite subset. Taking $j$ sufficiently large, we may additionally assume that $\psi_j(gh)=\psi_j(g)\psi_j(h)$ whenever $g,h,gh\in F$. Moreover, if $g,h \in F$ are distinct, then $\psi_j(gh^{-1})\neq 1_{G_{m_j}}$ for all sufficiently large $j$. Hence, since $F$ is finite and $(\psi_j)$ is a partial-homomorphism, taking $j$ sufficiently large again, we may assume that for all distinct $g,h\in F$,        
\begin{equation*}
    \psi_j(g)=\psi_j(gh^{-1})\psi_j(h)\neq\psi_j(h).
\end{equation*}
Thus $\psi_j \vert_F$ is injective for sufficiently large $j$. Therefore, $\Gamma$ is LE-$\gpclass$. Part \textup{(i)} and \textup{(ii)} are proven completely analogously to part \textup{(iii)} and \textup{(iv)} respectively.  
\end{proof}

\begin{ex}\label[example]{all_implications_ex}
Let us apply \Cref{approx+vfs} to our examples. 
\begin{itemize}
\item[\textup{(i)}] A sofic group that is $\weak$-$\vf$-permutation-stable (resp. $\weak$-$\vf$-locally-permutation-stable) is residually finite (resp. LEF).
\item[\textup{(ii)}] A hyperlinear group that is $\weak$-$\vf$-Hilbert--Schmidt-stable (resp. $\weak$-$\vf$-locally-Hilbert--Schmidt-stable) is MAP (resp. LEF).
\item[\textup{(iii)}] An MF group that is $\weak$-$\vf$-operator-norm-stable (resp. $\weak$-$\vf$-locally-operator-norm-stable) is MAP (resp. LEF). 
\item[\textup{(iv)}] A $\mathcal{U}_p$-approximable group that is $\weak$-$\vf$-$\mathcal{U}_p$-stable (resp. $\weak$-$\vf$-locally-$\mathcal{U}_p$-stable) is MAP (resp. LEF).  
\item[\textup{(v)}] A $K$-linear sofic group that is $\weak$-$K$-rank-stable (resp. $\weak$-locally-$K$-rank-stable) is residually linear over $K$ (resp. LEF).
\item[\textup{(vi)}] A weakly sofic group that is $\weak$-finite-stable (resp. $\weak$-locally-finite-stable) is residually finite (resp. LEF).
\end{itemize}
\end{ex}

Groups that are not $\mathcal{U}_p$-approximable for finite $p$ were found by proving there exist $\mathcal{U}_p$-stable groups that are not MAP \cite{DCGLT20, LO20, BDL26}.

\subsection{Direct limits} Let us recall the definition of a direct limit and show certain properties we have defined are preserved under direct limits. 

\begin{defn}
Let $(I,\leq)$ be a directed set. A \emph{direct system of groups} $(\Gamma_i, \rho_{i,j})_{i,j \in I}$ indexed by $I$ consists of groups $(\Gamma_i)_{i\in I}$ and for every $i \leq j$ homomorphisms $\rho_{i,j}\colon \Gamma_i\to\Gamma_j$ such that $\rho_{i,i}=\id_{\Gamma_i}$ and $\rho_{j,k}\circ\rho_{i,j}=\rho_{i,k}$ whenever $i\leq j\leq k$. Its \emph{direct limit} is a group defined by 
\begin{equation*}
\varinjlim_{i \in I}\Gamma_i= \left( \bigsqcup_{i\in I}\Gamma_i \right)/ \sim
\end{equation*}
where, for $x\in\Gamma_i$ and $y\in\Gamma_j$, we set $x \sim y$ if there exists an upper bound $k \geq i,j$ such that $\rho_{i,k}(x)=\rho_{j,k}(y)$. For $x\in\Gamma_i$ and $y\in\Gamma_j$ and upper bound $k \geq i,j$ we define its binary operation by $[x]\cdot[y]=\bigl[\rho_{i,k}(x)\rho_{j,k}(y)\bigr]$. For each $i\in I$ we will define the \emph{canonical homomorphism} $\rho_i\colon\Gamma_i\to\varinjlim_{i \in I}\Gamma_i$ by $\rho_i(x)=[x]$.
\end{defn}

\begin{rmrk}
Recall that the direct limit is characterised by the following universal property. Let $(\Gamma_i,\rho_{i,j})_{i,j\in I}$ be a direct system of groups, and let $\Gamma$ be a group equipped with homomorphisms $\rho_i\colon\Gamma_i\to\Gamma$ satisfying
$\rho_j\circ\rho_{i,j}=\rho_i$ whenever $i\le j$. Then $\Gamma$ is a direct limit of the system, with canonical homomorphisms $\rho_i$, if and only if, for every group $H$ and every family of homomorphisms $(f_i\colon\Gamma_i\to H)_{i\in I}$ satisfying $f_j\circ\rho_{i,j}=f_i$ whenever $i\le j$, there exists a unique homomorphism $f\colon\Gamma\to H$ such that $f\circ\rho_i=f_i$ for every $i \in I$.
\end{rmrk}

The following Proposition follows from general results on local embeddability and direct limits. For example, see \cite[Lemma 3.10]{DMR2008}.

\begin{propn} \label[proposition]{LE-C-dl}
Let $(\Gamma_i, \rho_{i,j})_{i,j \in I}$ be a direct system of groups with direct limit $\Gamma = \varinjlim_{i \in I}\Gamma_i$. Suppose $\gpclass$ is a class of groups such that $\Gamma_i$ is LE-$\gpclass$ for all $i \in I$. Then $\Gamma$ is LE-$\gpclass$.
\end{propn}
\begin{proof}
Let $F \subseteq \Gamma$ be finite. Since there are only finitely many elements of $F$ and finitely many relations $gh=k$ with $g,h,k\in F$, there exist an index $i \in I$ and a finite subset $F_i \subseteq \Gamma_i$ such that the canonical homomorphism $\rho_i \colon \Gamma_i \to \Gamma$ restricts to a bijection $\theta \colon F_i\to F$ and all these relations hold for the corresponding elements of $F_i$. Since $\Gamma_i$ is LE-$\gpclass$, the set $F_i$ admits a local embedding into some group $H \in \mathcal{C}$. Composing this local embedding with $\theta^{-1}$ gives a local embedding of $F$ into $H$. Hence, $\Gamma$ is LE-$\gpclass$. 
\end{proof}

Preservation of local-$\mathcal{G}$-stability under countable ascending unions of countable groups, including its flexible and very flexible variants, was proved in \cite[Proposition 3.16]{fournier2025local}. A related result for local-permutation-stability under certain limits in the space of marked groups was proved in \cite[Proposition 3.6]{bradford2024local}.

\begin{lem} \label[lemma]{direct_lim}
Let $(\Gamma_r, \rho_{r, \ell})_{r, \ell \in \mathbb{N}}$ be a direct system of countable groups with direct limit $\Gamma = \varinjlim_{r \in \mathbb{N}}\Gamma_r$. Suppose $\gpfam$ is a family of metric groups such that $\Gamma_r$ is locally-$\gpfam$-stable for all $r \in \mathbb{N}$. Then $\Gamma$ is locally-$\mathcal{G}$-stable. If $\gpfam$ is a directed sequence of metric groups then the analogous statement holds for $\constc$-local-$\mathcal{G}$-stability for all $\constc \in [0,1]$.      
\end{lem}
\begin{proof}
Let $(\varphi_j \colon \Gamma \to G_{i_j})$ be an almost-homomorphism of $\Gamma$. Since $\Gamma$ is countable, fix a nested exhaustive sequence $(F_r)$ of finite subsets of $\Gamma$ satisfying $F_r \cdot F_r\subseteq F_{r+1}$, meaning 
\begin{equation*}
F_1\subseteq F_2\subseteq\ldots\subseteq\Gamma \qquad \text{and} \qquad \Gamma=\bigcup_{r\in\mathbb{N}}F_r\text{.}
\end{equation*}
Recall the canonical homomorphisms $\rho_r\colon\Gamma_r\to\Gamma$. For each $r$, there exist an index $q_r$ and a map $\theta_r\colon F_{r+1}\to\Gamma_{q_r}$ such that $\rho_{q_r}\circ\theta_r=\id_{F_{r+1}}$ and 
\begin{equation} \label{F_r}
\theta_r(gh)=\theta_r(g)\theta_r(h)  \quad \text{for all } g,h\in F_r\text{.}
\end{equation}
Such $q_r$ and $\theta_r$ exist because the finitely many elements of $F_{r+1}$ and the finitely many relations $gh=k$ with $g,h\in F_r$ can all be realised at a sufficiently late stage of the direct system. Define $\beta_j^r=\varphi_j\circ\rho_{q_r}$ for each $r \in \mathbb{N}$. The sequence $(\beta_j^r\colon\Gamma_{q_r}\to G_{i_j})$ is an almost-homomorphism of $\Gamma_{q_r}$.         

Suppose first that $\gpfam$ is a family of metric groups and $\Gamma_r$ is locally-$\gpfam$-stable for all $r \in \mathbb{N}$. Then for all $r \in \mathbb{N}$ there exists a partial-homomorphism $(\psi_j^r\colon\Gamma_{q_r}\to G_{i_j})$ such that $(\beta_j^r)$ is close to $(\psi_j^r)$. Let $(N_r)$ be a strictly increasing sequence such that, for all $r \in \mathbb{N}$, whenever $j\geq N_r$,  
\begin{equation} \label{par}
 \psi_j^r\bigl(\theta_r(gh)\bigr) = \psi_j^r\bigl(\theta_r(g)\bigr) \psi_j^r\bigl(\theta_r(h)\bigr)
 \quad \text{for all } g,h\in F_r\text{,} 
\end{equation}
and
\begin{equation} \label{clo}
d_{i_j}\bigl(\varphi_j(g),\psi_j^r(\theta_r(g))\bigr)<\frac1r \quad \text{for all } g\in F_r\text{.}
\end{equation}
Such a choice is possible because $F_r$ is finite. Indeed, for each fixed $r$, Equation (\ref{par}) holds for all sufficiently large $j$ by Equation (\ref{F_r}) and the fact that $(\psi_j^r)$ is a partial-homomorphism. Equation (\ref{clo}) holds for all sufficiently large $j$ because $\beta_j^r \circ \theta_r = \varphi_j$ and $(\beta_j^r)$ is close to $(\psi_j^r)$.

Define $r(j)=\max\{r:N_r\leq j\}$ when the set $\{r:N_r\leq j\}$ is non-empty, and let $r(j)$ be arbitrary for the finitely many indices for which this set is empty. For all $j \in \mathbb{N}$, define the map $\psi_j \colon \Gamma \to G_{i_j}$ by  
\begin{equation*}
\psi_j(g)=
    \begin{cases}
        \big( \psi_j^{r(j)} \circ \theta_{r(j)} \big)(g),
            &g\in F_{r(j)},\\
        1_{G_{i_j}},&g\notin F_{r(j)}.
    \end{cases}
\end{equation*}
By construction, $r(j)\to\infty$ as $j \to \infty$. Equation (\ref{par}) shows that $(\psi_j)$ is a partial-homomorphism of $\Gamma$, and Equation (\ref{clo}) shows that $(\varphi_j)$ is close to $(\psi_j)$. Thus $\Gamma$ is locally-$\mathcal{G}$-stable.

Now fix $\constc \in [0,1]$ and suppose that $\gpfam$ is a directed sequence of metric groups such that $\Gamma_r$ is $\constc$-locally-$\gpfam$-stable for all $r \in \mathbb{N}$. Then for all $r \in \mathbb{N}$ there exists a partial-homomorphism $(\psi_j^r\colon\Gamma_{q_r}\to G_{m_j})$ such that $(\beta_j^r)$ is very-flexibly-close to $(\psi_j^r)$ and 
\begin{equation*}
\limsup_{j \rightarrow \infty} \left(\frac{i_j}{m_j^r} \right)\in [\constc,1] \text{.}
\end{equation*}
Again, let $(N_r)$ be a strictly increasing sequence such that, for all $r \in \mathbb{N}$, whenever $j\geq N_r$,
\begin{equation*} 
 \psi_j^r\bigl(\theta_r(gh)\bigr) = \psi_j^r\bigl(\theta_r(g)\bigr) \psi_j^r\bigl(\theta_r(h)\bigr)
 \quad \text{for all } g,h\in F_r\text{,} 
\end{equation*}
and 
\begin{equation*} 
D_{i_j}\bigl(\varphi_j(g),\psi_j^r(\theta_r(g))\bigr)<\frac1r \quad \text{for all } g\in F_r\text{,}
\end{equation*}
while also satisfying 
\begin{equation} \label{eq_alpha}
    \frac{i_{N_r}}{m_{N_r}^r}>\constc-\frac1r\text{.}
\end{equation}
Again, define $r(j)=\max\{r:N_r\leq j\}$ when the set $\{r:N_r\leq j\}$ is non-empty, and let $r(j)$ be arbitrary for the finitely many indices for which this set is empty. For all $j \in \mathbb{N}$, define $m_j=m_j^{r(j)}$ and define the map $\psi_j \colon \Gamma \to G_{m_j}$ by  
\begin{equation*}
\psi_j(g)=
    \begin{cases}
        \big( \psi_j^{r(j)} \circ \theta_{r(j)} \big) (g),
            &g\in F_{r(j)},\\
        1_{G_{m_j}},&g\notin F_{r(j)}.
    \end{cases}
\end{equation*}
Then $(\psi_j)$ is a partial-homomorphism and $(\varphi_j)$ is very-flexibly-close to $(\psi_j)$. Since $r(N_r)=r$, it follows that $m_{N_r}=m_{N_r}^{r}$; hence Equation (\ref{eq_alpha}) gives
\begin{equation*}
\limsup_{j \rightarrow \infty} \left(\frac{i_j}{m_j} \right)\in [\constc,1] \text{.}
\end{equation*}
Thus $\Gamma$ is $\constc$-locally-$\mathcal{G}$-stable. 
\end{proof}

\begin{rmrk}
The proof of \Cref{direct_lim} does not extend to $\weak$-local-$\gpfam$-stability. Indeed, if $(\varphi_j \colon \Gamma \to G_{i_j})$ is separating, then $(\beta_j^r\colon\Gamma_{q_r}\to G_{i_j})$ need not be separating, since the canonical homomorphism $\rho_r\colon\Gamma_r\to\Gamma$ may have a nontrivial kernel. If all the canonical homomorphisms $\rho_r$ are injective, however, the proof works. Therefore, $\weak$-local-$\gpfam$-stability (and $\weak$-$\constc$-local-$\gpfam$-stability) are preserved under ascending unions.  
\end{rmrk}

\begin{rmrk}
\Cref{direct_lim} is also true for a direct system $(\Gamma_i, \rho_{i,j})_{i,j \in I}$ with arbitrary directed set $I$. Indeed, since $\Gamma$ and all the groups $\Gamma_i$ are countable, a standard diagonal argument produces a countable directed subset $J\subseteq I$ such that 
\begin{equation*}
\Gamma\cong\varinjlim_{j\in J}\Gamma_j\text{.}
\end{equation*}
Since $J$ is a countable directed set, it admits an increasing cofinal sequence $(j_n)_{n\in\mathbb{N}}$. Consequently, $\Gamma\cong\varinjlim_{n\in\mathbb{N}}\Gamma_{j_n}$. This proves \Cref{main_dirlim}.  
\end{rmrk}

\begin{ex}
Countable free groups are $\gpfam$-stable for any family $\gpfam$ of metric groups by the universal property of free groups and \cite[Lemma 3.2]{fournier2025local}. Therefore, all countable locally free groups are locally-$\gpfam$-stable by \Cref{main_dirlim}. Note that all countable locally free groups are LEF by \Cref{LE-C-dl}, and hence $\gpfam$-approximable for all families in \Cref{approx-examples} by \Cref{LEF-gives-approx}. 

For each family $\gpfam$ in Examples \ref{ex_perm_def}-\ref{ex_weak_sofic_stab}, we show that there are uncountably many pairwise non-isomorphic groups that are locally-$\gpfam$-stable but not $\gpfam$-stable. This gives the examples requested by Bradford \cite[Problem 6.8]{bradford2024local} for each type of metric approximation discussed there. Finite groups are known to be $\gpfam$-stable for Examples \ref{ex_perm_def}-\ref{rank-metric}. Indeed, finite groups are $K$-rank-stable for every choice of field $K$ \cite[Proposition 6.2 and Section 6.2]{MallahiKaraiMohammadiYekta2025}, and, as stated in the Introduction, virtually free groups are $\gpfam$-stable for the remaining cases. Hence, countable locally finite groups are locally-$\gpfam$-stable by \Cref{main_dirlim}. Note that all countable locally finite groups are LEF and hence $\gpfam$-approximable for all families in \Cref{approx-examples} by \Cref{LEF-gives-approx}. Let $\FAlt(\mathbb{N})$ denote the group of finitely supported even permutations on $\mathbb{N}$. By \cite[Theorem 3.2]{Hall2006}, $\FAlt(\mathbb{N})$ is simple and admits no faithful finite-dimensional linear representation over any field. Therefore $\FAlt(\mathbb{N})$ is not residually linear over any field and not MAP. Let $P$ be any set of primes and let $C_P=\bigoplus_{p\in P}C_p$. Then considering the groups $\FAlt(\mathbb{N}) \times C_P$ for all such sets $P$ gives uncountably many pairwise non-isomorphic locally finite groups that are not residually linear over any field or MAP. Indeed, since $\FAlt(\mathbb{N})$ is perfect, the abelianisation of $\FAlt(\mathbb{N})\times C_P$ is isomorphic to $C_P$, which contains an element of prime order $p$ if and only if $p\in P$. Therefore, by \Cref{{all_implications_ex}}\textup{(i)-(v)}, there are uncountably many pairwise non-isomorphic locally-$\gpfam$-stable groups that are not $\gpfam$-stable for Examples \ref{ex_perm_def}-\ref{rank-metric}.

The remaining case is finite-stability. The group of rationals $\mathbb{Q}$ is a locally free group that is not residually finite. Let $P$ be a set of primes and consider the locally free group $H_P = \mathbb{Z}[1/p\mid p\in P]$. Then considering the groups $\mathbb{Q} * H_P$ for all such sets $P$ gives uncountably many pairwise non-isomorphic locally free groups that are not residually finite. Indeed, the abelianisation of $\mathbb{Q}*H_P$ is isomorphic
to $\mathbb{Q}\oplus H_P$, on which multiplication by a prime
$p$ is surjective if and only if $p\in P$. Then, by \Cref{{all_implications_ex}}\textup{(vi)}, there are uncountably many pairwise non-isomorphic locally-finite-stable groups that are not finite-stable.    

Bradford \cite[Theorem 1.6]{bradford2024local} exhibited uncountably many pairwise non-isomorphic finitely generated groups that are locally-permutation-stable but not permutation-stable. Fournier-Facio, Gerasimova and Spaas \cite[Theorem E]{fournier2025local} proved the analogous result for Hilbert--Schmidt-stability.
\end{ex}

\section{Graphs of groups}

To construct examples of direct limits of locally-$\gpfam$-stable groups, we will use Bass--Serre theory. Let $\Lambda$ be a connected graph (as in \cite{Serre2003}) with vertex set $V(\Lambda)$ and edge set $E(\Lambda)$. Let $\iota(e) \in V(\Lambda)$ and $\tau(e) \in V(\Lambda)$ denote the initial and terminal vertex of $e \in E(\Lambda)$ respectively. Let $\edgebar{e}$ denote the edge $e$ with the opposite orientation, meaning $\iota(\edgebar{e})=\tau(e)$ and $\tau(\edgebar{e})=\iota(e)$. A \emph{graph of groups structure} $\Omega$ on $\Lambda$ consists of the following data:  
\begin{itemize}
\item[\textup{(i)}] a group $C_v$ for each vertex $v \in V(\Lambda)$;
\item[\textup{(ii)}] a group $C_e$ for each edge $e \in E(\Lambda)$, such that $C_{\edgebar{e}}=C_e$;   
\item[\textup{(iii)}] a monomorphism $\beta_e \colon C_e \hookrightarrow C_{\iota(e)}$ for each $e \in E(\Lambda)$. 
\end{itemize}
The groups $C_v$ and $C_e$ are called \emph{vertex groups} and \emph{edge groups} respectively. The maps $\beta_e$ will be called \emph{attaching maps}. The pair $(\Lambda , \Omega)$ is called a \emph{graph of groups}. We say $(\Lambda , \Omega)$ is a \emph{finite graph of finite groups} when $\Lambda$ is finite and every vertex group in $\Omega$ is finite.  

\begin{defn}
Let $(\Lambda , \Omega)$ be a graph of groups and $T$ a maximal tree in $\Lambda$. The \emph{fundamental group} of $(\Lambda , \Omega)$ relative to $T$ is defined as    
\begin{equation*}
    \pi_1(\Lambda,\Omega, T) = \left( \left( \mathop{\ast}_{v \in V(\Lambda)}C_v\right) \ast \mathbb{F}(E(\Lambda)) \right) \bigg/ N
\end{equation*}
where $\mathbb{F}(E(\Lambda))$ is the free group with basis $E(\Lambda)$, and $N = \langle \langle N_{\Lambda} \cup N_{\Omega} \cup N_{T} \rangle \rangle$ such that 
\begin{itemize}
\item[\textup{(i)}]  $N_{\Lambda} = \{ e \edgebar{e} : e \in  E(\Lambda) \}$;
\item[\textup{(ii)}]  $N_{\Omega} = \{ e \beta_{\edgebar{e}}(s)\edgebar{e}\beta_{e}(s)^{-1} : e \in  E(\Lambda),\ s\in C_e \}$; 
\item[\textup{(iii)}] $N_{T} = \{ e : e \in E(T) \}$.
\end{itemize}
The isomorphism type of $\pi_1(\Lambda,\Omega, T)$ is independent of the choice of $T$ \cite[Proposition 20]{Serre2003} and so can be referred to as the fundamental group of $(\Lambda , \Omega)$ and is denoted by $\pi_1(\Lambda,\Omega)$.   
\end{defn}

A graph of groups $(\Lambda',\Omega')$ is a \emph{subgraph of subgroups} of
$(\Lambda,\Omega)$, written $(\Lambda',\Omega')\subseteq(\Lambda,\Omega)$, if $\Lambda'$ is a connected subgraph of $\Lambda$, and for $\Omega'$ the following conditions hold:
\begin{itemize}
\item[\textup{(i)}] the vertex groups satisfy $C'_v \leq C_v$ for every $v\in V(\Lambda')$;
\item[\textup{(ii)}] the edge groups satisfy $C'_e \leq C_e$ for every $e\in E(\Lambda')$; 
\item[\textup{(iii)}] the attaching maps satisfy $\beta_e'= \beta_e \vert_{C_e'}$ for every $e\in E(\Lambda')$.   
\end{itemize}
Note that any maximal tree in $\Lambda'$ extends to a maximal tree in $\Lambda$. If $T'$ and $T$ are maximal trees in $\Lambda'$ and $\Lambda$ respectively, such that $T'$ is a subgraph of $T$, then there is a natural homomorphism $\pi_1(\Lambda',\Omega',T') \to \pi_1(\Lambda,\Omega,T)$ that sends every element of a vertex group $C'_v$ to the same element in $C_v$ and every edge in $E(\Lambda')$ to the same edge in $E(\Lambda)$. 

Let $I$ be a directed set, and let $(\Lambda_i,\Omega_i)_{i\in I}$ be a direct system of graphs of groups such that $(\Lambda_i,\Omega_i)\subseteq(\Lambda_j,\Omega_j)$ whenever $i\leq j$. Define
\begin{equation*}
\Lambda=\bigcup_{i\in I}\Lambda_i \qquad \text{and} \qquad \Omega =\bigcup_{i\in I}\Omega_i 
\end{equation*}
where $\Omega$ is the graph of groups structure on $\Lambda$ defined by each vertex group $C_v$ being equal to the union of all vertex groups in the direct system corresponding to $v$, and each edge group $C_e$ being equal to the union of all edge groups corresponding to $e$. Each attaching map $\beta_e$ is defined to be the unique map such that its restriction to any edge group corresponding to $e$ in some $\Omega_i$ is equal to the corresponding attaching map for $e$ in $\Omega_i$. 

The following Lemma shows that, with compatible choices of maximal trees, the fundamental group of $(\Lambda , \Omega)$ is the direct limit of the fundamental groups from the directed system.

\begin{lem}[{\cite[Lemma 3.2]{GandiniMeinertRueping}}] \label[lemma]{dir_lim_graph}
Let $(\Lambda_i,\Omega_i)_{i\in I}$ and $(\Lambda , \Omega)$ be as above. For every $i \in I$, let $T_i$ be a maximal tree in $\Lambda_i$ such that $T_i\subseteq T_j$ whenever $i\leq j$. Consider the directed system of the fundamental groups defined by the natural homomorphisms $\pi_1(\Lambda_i,\Omega_i,T_i) \to \pi_1(\Lambda_j,\Omega_j,T_j)$ whenever $i \leq j$ in $I$. Then 
\begin{equation*}
T=\bigcup_{i\in I}T_i 
\end{equation*}
is a maximal tree in $\Lambda$, and 
\begin{equation*}
\pi_1(\Lambda,\Omega,T) \cong \varinjlim_{i\in I}\pi_1(\Lambda_i,\Omega_i,T_i)\text{.}
\end{equation*}
\end{lem}
\begin{proof}
First observe that $T$ is a maximal tree in $\Lambda$. Indeed, any two vertices of $\Lambda$ belong to some common $\Lambda_i$ and are joined in $T_i$, while any finite reduced closed path in $T$ would be contained in some $T_i$, contradicting the fact that $T_i$ is a tree.

Every finite collection of generators and relators in the defining presentation of $\pi_1(\Lambda,\Omega,T)$ is contained in the presentation of $\pi_1(\Lambda_i,\Omega_i,T_i)$ for some $i\in I$. Thus $\pi_1(\Lambda,\Omega,T)$ satisfies the universal property of the direct limit.   
\end{proof}

\begin{lem} \label[lemma]{dir_lim_graphs_vf}
Let $(\Lambda , \Omega)$ be a graph of groups such that $\Lambda$ is countable and every vertex group in $\Omega$ is countable and locally finite. Then $\pi_1(\Lambda , \Omega)$ is isomorphic to a direct limit, indexed by $\mathbb{N}$, of fundamental groups of finite graphs of finite groups.   
\end{lem}
\begin{proof}
Fix a maximal tree $T$ of $\Lambda$. Since $\Lambda$ has countably many vertices and edges, there exists a nested exhaustive sequence $(T_n)_{n \in \mathbb{N}}$ of finite subtrees of $T$, meaning 
\begin{equation*}
T_1 \subseteq T_2 \subseteq \ldots \subseteq T \qquad \text{and} \qquad T= \bigcup_{n \in \mathbb{N}}T_n\text{.}
\end{equation*}
We can then define a nested exhaustive sequence $(\Lambda_n)_{n \in \mathbb{N}}$ of finite connected subgraphs of $\Lambda$ such that $T_n$ is a maximal tree of $\Lambda_n$ for all $n \in \mathbb{N}$. 

For every vertex group $C_v$ in $\Omega$ define a nested exhaustive sequence $(F_{v,n})_{n \in \mathbb{N}}$ of finite subsets, which exists since every vertex group is countable. Similarly, for every edge group $C_e$ in $\Omega$ define a nested exhaustive sequence $(F_{e,n})_{n \in \mathbb{N}}$ of finite subsets such that $F_{\edgebar{e},n} = F_{e,n}$ for all $e \in E(\Lambda)$ and $n \in \mathbb{N}$. Define the groups $C_{e,n}=\langle F_{e,n} \rangle_{C_e}$ for every $e \in E(\Lambda)$ and $n \in \mathbb{N}$, which are finite since every vertex group $C_v$ is locally finite. Define the sets
\begin{equation*}
    R_{v,n} =\bigcup_{\substack{e\in E(\Lambda_n),\\ \iota(e)=v}} \beta_e(C_{e,n}) \quad \text{for every } v \in V(\Lambda)\text{,}\ n \in \mathbb{N}\text{,}
\end{equation*}
which are finite owing to each group $\beta_e(C_{e,n})$ being finite and $\Lambda_n$ being finite. Define the groups 
\begin{equation*}
C_{v,n}= \langle F_{v,n} \cup R_{v,n} \rangle_{C_v} \quad \text{for every } v \in V(\Lambda)\text{,}\ n \in \mathbb{N}\text{,}
\end{equation*}
which are finite since every vertex group $C_v$ is locally finite. For $n \in \mathbb{N}$ fixed, $\beta_e(C_{e,n}) \leq C_{\iota(e),n}$ for all $e \in E(\Lambda_n)$. For a fixed $n \in \mathbb{N}$, let us define the monomorphisms $\beta_{e,n} \colon C_{e,n} \hookrightarrow C_{\iota(e),n}$ by $\beta_{e,n} = \beta_e \vert_{C_{e,n}}$ for all $e \in E(\Lambda_n)$. 

Let $\Omega_n$ be the graph of group structure on $\Lambda_n$ defined by vertex groups $C_{v,n}$ for every $v \in V(\Lambda_n)$, edge groups $C_{e,n}$ for every $e \in E(\Lambda_n)$, and attaching maps $\beta_{e,n}$ for every $e \in E(\Lambda_n)$. By construction, 
\begin{equation*}
\Omega =\bigcup_{n\in \mathbb{N}}\Omega_n 
\end{equation*}
as in \Cref{dir_lim_graph}. Considering the natural homomorphisms $\pi_1(\Lambda_n,\Omega_n,T_n) \to \pi_1(\Lambda_m,\Omega_m,T_m)$ whenever $n \leq m$ in $\mathbb{N}$, by \Cref{dir_lim_graph} we conclude that 
\begin{equation*}
\pi_1(\Lambda,\Omega,T) \cong \varinjlim_{n\in \mathbb{N}}\pi_1(\Lambda_n,\Omega_n,T_n)\text{.}
\end{equation*}
\end{proof}

\subsection{Virtually free groups} Let us give some known properties of virtually free groups that we will need to prove \Cref{main_action}.

\begin{thm}[{\cite[Chapter~IV, Theorem 1.6 and Corollary 1.9]{DicksDunwoody1989}}] \label[theorem]{vf_equiv}
Let $\Gamma$ be a countable group. The following three statements are equivalent:
\begin{itemize}
\item[\textup{(i)}] The group $\Gamma$ is virtually free. 
\item[\textup{(ii)}] There exists a tree on which $\Gamma$ acts such that the vertex stabilisers have uniformly bounded finite order.   
\item[\textup{(iii)}]  The group $\Gamma$ is isomorphic to the fundamental group of a graph of groups of which the vertex groups have uniformly bounded finite order. 
\end{itemize}
The following three statements are also equivalent:  
\begin{itemize}
\item[\textup{(iv)}] The group $\Gamma$ is finitely generated and virtually free. 
\item[\textup{(v)}] There exists a tree $T$ on which $\Gamma$ acts such that $\Gamma \backslash T$ is finite and the vertex stabilisers have finite order.   
\item[\textup{(vi)}]  The group $\Gamma$ is isomorphic to the fundamental group of a finite graph of finite groups.
\end{itemize}
\end{thm}

\begin{lem} \label[lemma]{action_dirlim_vf}
Suppose the countable group $\Gamma$ acts on a tree such that every vertex stabiliser is locally finite. Then $\Gamma$ is isomorphic to a direct limit, indexed by $\mathbb{N}$, of finitely generated virtually free groups.
\end{lem}
\begin{proof}
Let $T$ be a tree on which $\Gamma$ acts with locally finite vertex stabilisers. Fix $v\in V(T)$ and let $T_0$ be the subtree spanned by the orbit $\Gamma \cdot v$. Since $\Gamma$ is countable, $T_0$ is a countable $\Gamma$-invariant subtree, and all its vertex stabilisers are locally finite. Let $T_0'$ be the barycentric subdivision of $T_0$. The induced action of $\Gamma$ on $T_0'$ is without inversions. The stabilisers of the original vertices are unchanged. If $m_e \in V(T_0')$ is the midpoint of an edge $e \in E(T_0)$ with endpoints $u,v \in V(T_0)$, then $\Gamma_{m_e}$ contains $\Gamma_u\cap\Gamma_v$ as a subgroup of index at most two. Hence, $\Gamma_{m_e}$ is locally finite. Thus $\Gamma$ acts without inversions on the countable tree $T_0'$ such that the vertex stabilisers are locally finite. By the Structure Theorem \cite[Chapter~I, Theorem~4.1]{DicksDunwoody1989}, $\Gamma$ is isomorphic to the fundamental group of a countable graph of groups $(\Lambda,\Omega)$ whose vertex groups are countable and locally finite. By \Cref{dir_lim_graphs_vf}, $\pi_1(\Lambda,\Omega)$ is a direct limit, indexed by $\mathbb{N}$, of fundamental groups of finite graphs of finite groups. By \Cref{vf_equiv}, all of the groups in the direct system are finitely generated and virtually free.
\end{proof}

\begin{thm} \label[theorem]{vf_stab}
All finitely generated virtually free groups are 
\begin{itemize}
\item[\textup{(i)}] permutation-stable;
\item[\textup{(ii)}] Hilbert--Schmidt-stable;
\item[\textup{(iii)}] unnormalized-Schatten-$p$-stable for every $1\leq p \leq \infty$.
\end{itemize}
\end{thm}
\begin{proof}
Part \textup{(i)} is \cite[Theorem A]{lazarovich2023virtually}. Part \textup{(ii)} was shown in \cite{GerasimovaShchepin2024}. Part \textup{(iii)} is \cite[Lemma 2.19]{glebe2023frobenius}. 
\end{proof}

\begin{qu} \label[question]{vf_rank_stab}
Let $K$ be a field. Is every finitely generated virtually free group $K$-rank-stable?
\end{qu}

\begin{ex}
Note that even the cyclic group $C_2$ is not finite-stable. Indeed, writing $C_2$ and $C_4$ additively, for each $j\in\mathbb{N}$ equip $C_4$ with the bi-invariant metric of diameter one defined by
\begin{equation*}
d_j(x,y)=
\begin{cases}
0, & x=y\text{,}\\
1/j, & x-y=2\text{,}\\
1, & \text{otherwise,}
\end{cases}
\quad \text{for } x,y\in C_4\text{.}
\end{equation*}
Consider the sequence of maps $(\varphi_j\colon C_2\to C_4)$ defined by $\varphi_j(0)=0$ and $\varphi_j(1)=1$. Each $\varphi_j$ preserves addition for every pair of elements except $(1,1)$. Moreover,
\begin{equation*}
d_j(\varphi_j(1+1),\varphi_j(1)+\varphi_j(1))
    =d_j(0,2)=\frac{1}{j}\to 0
    \quad\text{as } j\to\infty\text{.}
\end{equation*}
Hence, $(\varphi_j)$ is an almost-homomorphism. However, for every sequence of homomorphisms $(\psi_j\colon C_2\to C_4)$, we have $\psi_j(1)\in\{0,2\}$ and hence $d_j(\varphi_j(1),\psi_j(1))=1$ for all $j\in\mathbb{N}$. Therefore, $(\varphi_j)$ is not close to any sequence of homomorphisms. Since $C_2$ is finitely presented, it is also not locally-finite-stable.
\end{ex}

\begin{proof}[Proof of \Cref{main_action}]
Suppose the countable group $\Gamma$ acts on a tree such that every vertex stabiliser is locally finite. By \Cref{action_dirlim_vf}, $\Gamma$ is isomorphic to a direct limit, indexed by $\mathbb{N}$, of finitely generated virtually free groups. By \Cref{vf_stab} and \Cref{direct_lim}, we conclude $\Gamma$ has properties \textup{(i)}, \textup{(ii)}, and \textup{(iii)}.    
\end{proof}

\begin{rmrk}\label[remark]{vf-LEF}
Virtually free groups are residually finite and hence LEF. Therefore every group $\Gamma$ satisfying the hypotheses of \Cref{main_action} is LEF by \Cref{action_dirlim_vf} and \Cref{LE-C-dl}.
\end{rmrk}

\subsection{Examples of direct limits of virtually free groups} Let us give some examples of groups that satisfy the hypothesis of \Cref{main_action}. 

\begin{lem} \label[lemma]{QbyH}
Let $H$ be a locally finite group, and let $Q$ be a group that acts on a tree such that the vertex stabilisers have finite order. Suppose $\Gamma$ is the extension of $Q$ by $H$. Then $\Gamma$ acts on a tree such that every vertex stabiliser is locally finite. 
\end{lem}
\begin{proof}
By barycentric subdivision, $Q$ acts without inversions on a tree $T$ such that the vertex stabilisers have finite order. There exists a short exact sequence 
\begin{equation*}
    1 \longrightarrow H \longrightarrow \Gamma \overset{p}{\longrightarrow} Q \longrightarrow 1\text{.}
\end{equation*}
Define an action of $\Gamma$ on $T$ by $g \cdot x = p(g) \cdot x$ for all $g \in \Gamma$ and $x \in T$. Then for each $x \in T$ the stabilisers under the $\Gamma$-action and $Q$-action satisfy the short exact sequence 
\begin{equation*}
    1 \longrightarrow H \longrightarrow \Gamma_x \longrightarrow Q_x \longrightarrow 1\text{.}
\end{equation*}
Since $Q_x$ is finite and $H$ is locally finite, we conclude that $\Gamma_x$ is locally finite.  
\end{proof}

Therefore, for countable $H$ and $Q$ as in \Cref{QbyH}, the extension of $Q$ by $H$ satisfies the stability properties in \Cref{main_action}. This, for example, includes all countable (locally finite)-by-(virtually free) groups (by \Cref{vf_equiv}).

\begin{rmrk}
Every countable (locally finite)-by-(virtually cyclic) group $\Gamma$ satisfies the stability properties in \Cref{main_action}. Since $\Gamma$ is amenable, being locally-Hilbert--Schmidt-stable implies that $\Gamma$ satisfies the local character criterion of \cite[Theorem B]{fournier2025local}. Moreover, if $\Gamma$ is finitely generated, then being locally-permutation-stable implies that every invariant random subgroup of $\Gamma$ is partially cosofic by \cite[Theorem 1.7]{bradford2024local}.  
\end{rmrk}

\begin{ex} \label[example]{wr_ex}
Let $\Delta$ be a finite group and let $V$ be a countable virtually free group acting on a countable set $X$. Then the restricted permutational wreath product 
\begin{equation*}
\Gamma = \Delta \wr_X V
\end{equation*}
is a countable (locally finite)-by-(virtually free) group, and hence satisfies all the stability properties in \Cref{main_action}. In particular, this proves Conjecture 6.2 of \cite{bradford2024local}. 

If $\Delta$ is non-abelian and the action $V\curvearrowright X$ has an infinite orbit $O$, then the subgroup $\Delta\wr_O V\leq\Gamma$ is not MAP by \cite[Corollary G\textup{(i)}]{bekka2024bohr}. Consequently, $\Gamma$ is not MAP, and hence not residually finite. By \Cref{vf-LEF}, $\Gamma$ is LEF, so \Cref{LEF-gives-approx} shows that it is $\gpfam$-approximable for every metric family in \Cref{approx-examples}. \Cref{approx+vfs}  therefore implies that $\Gamma$ satisfies none of the corresponding non-local stability properties in \Cref{main_action}, including their weak very flexible versions. 
\end{ex}

\begin{ex} \label[example]{sym_ex}
Let $V$ be a countable virtually free group acting on a countable set $X$. Let $\FSym(X)$ denote the group of finitely supported permutations of $X$, and let $\FAlt(X)$ denote its subgroup of even permutations. The action of $V$ on $X$ induces, by conjugation, an action on $\FSym(X)$ that preserves $\FAlt(X)$. The associated semidirect products
\begin{equation*}
\mathbb{S}(V,X) = \FSym(X) \rtimes V \text{,} \qquad \mathbb{A}(V,X) = \FAlt(X) \rtimes V
\end{equation*}
are called the \emph{symmetric enrichment} and \emph{alternating enrichment} of the action $V\curvearrowright X$, respectively (see \cite[Section 6.1]{alekseev2026sofic}). Both groups are countable (locally finite)-by-(virtually free), and hence satisfy all the stability properties in \Cref{main_action}.

Suppose that $X$ is infinite. Then $\FAlt(X)$ is simple and admits no faithful finite-dimension\-al complex representation \cite[Theorem 3.2]{Hall2006}. Consequently, every finite-dimensional unitary representation of $\operatorname{FAlt}(X)$ is trivial. Since both enrichments contain $\FAlt(X)$, neither is MAP, and hence neither is residually finite. By Remarks \ref{vf-LEF} and \ref{LEF-gives-approx}, both groups are LEF and are $\gpfam$-approximable for every metric family in \Cref{approx-examples}. \Cref{approx+vfs} therefore implies that neither group satisfies any of the corresponding non-local stability properties in \Cref{main_action}, including their weak very flexible versions.
\end{ex}

\begin{ex} \label[example]{gl_ex}
Let $\Bbbk$ be a finite field and let $V$ be a countable virtually free group acting on a countable set $X$. Let $\Bbbk[X]$ denote the $\Bbbk$-vector space with basis $X$, and let $\operatorname{FGL}(X,\Bbbk)$ denote its group of linear automorphisms that fix all but finitely many basis vectors. The action of $V$ on $X$ induces, by conjugation, an action on $\FGL(X,\Bbbk)$. The associated semidirect product
\begin{equation*}
\mathcal{GL}(V,X,\Bbbk) = \FGL(X,\Bbbk) \rtimes V
\end{equation*}
is called the \emph{$\Bbbk$-general linear enrichment} of the action $V\curvearrowright X$ (see \cite[Section 6.2]{alekseev2026sofic}). This group is countable (locally finite)-by-(virtually free), and hence satisfies all the stability properties in \Cref{main_action}.

Suppose that $X$ is infinite. Permuting basis vectors gives an embedding
\begin{equation*}
    \FSym(X)\hookrightarrow \FGL(X,\Bbbk)
\end{equation*}
and therefore $\mathcal{GL}(V,X,\Bbbk)$ contains $\FAlt(X)$ as a subgroup. As shown in \Cref{sym_ex}, $\FAlt(X)$ is not MAP. Consequently, $\mathcal{GL}(V,X,\Bbbk)$ is neither MAP nor residually finite. By Remarks \ref{vf-LEF} and \ref{LEF-gives-approx}, $\mathcal{GL}(V,X,\Bbbk)$ is LEF and $\gpfam$-approximable for every metric family in \Cref{approx-examples}. \Cref{approx+vfs} therefore implies that $\mathcal{GL}(V,X,\Bbbk)$ does not satisfy any of the corresponding non-local stability properties in \Cref{main_action}, including their weak very flexible versions.     
\end{ex}

\begin{rmrk}
Suppose that Question \ref{vf_rank_stab} has an affirmative answer for a field $K$. Then, by Lemmas \ref{action_dirlim_vf} and \ref{main_dirlim}, every group satisfying the hypotheses of \Cref{main_action} is locally-$K$-rank-stable. In particular, this applies to all the groups in Examples \ref{wr_ex}, \ref{sym_ex}, and \ref{gl_ex}.
\end{rmrk}

\begin{rmrk}
The groups in Examples \ref{wr_ex}, \ref{sym_ex}, and \ref{gl_ex} are special cases
of the following halo product construction. Let $V$ be a countable virtually free group acting on a countable set $X$, and let $\mathcal{L}_X=\{L(Y):Y\subseteq X\}$ be a halo of groups over $X$ in the sense of \cite[Definition 2.1]{alekseev2026sofic}. Suppose that $L(Y)$ is finite whenever $Y$ is finite, and that $V$ acts on $L(X)$ by automorphisms satisfying $v \cdot L(Y)=L(v\cdot Y)$ for all $v\in V$ and $Y\subseteq X$. The groups $L(Y)$ with $Y$ finite form a countable directed family of finite subgroups whose union is $L(X)$. Hence $L(X)$ is countable and locally finite. The associated halo product $\Gamma=L(X)\rtimes V$ (see \cite[Definition 2.3]{alekseev2026sofic}) is therefore (locally finite)-by-(virtually free), and satisfies all the stability properties in \Cref{main_action}.
\end{rmrk}

\section{UAFI groups} \label[section]{section_UAFI}

Let $\Gamma$ be a discrete group, and let $\Sub(\Gamma)$ denote its space of subgroups, equipped with the Chabauty topology. Since $\Gamma$ is discrete, this coincides with the subspace topology inherited from $\{0,1\}^{\Gamma}$ with the product topology, where each subgroup is identified with its indicator function. The space $\Sub(\Gamma)$ is compact and Hausdorff, since it is a closed subspace of the compact Hausdorff space $\{0,1\}^{\Gamma}$. A sequence $(H_n)$ converges to $H$ in $\Sub(\Gamma)$ if and only if, for every finite subset $F\subseteq\Gamma$, we have $H_n\cap F=H\cap F$ for all sufficiently large $n$. Let $\Sub_{\findex}(\Gamma)$ denote the subspace of $\Sub(\Gamma)$ consisting of the finite-index subgroups of $\Gamma$.

\begin{defn}[Cornulier {\cite[Definition 1.1]{cornulier2014subgroups}}]
A subgroup $H$ of $\Gamma$ is  \emph{approximately of finite index} (AFI) in $\Gamma$ if, for every finitely presented group $P$ and every homomorphism $\rho \colon P \to \Gamma$, we have $\rho^{-1}(H) \in \overline{\Sub_{\findex}(P)}$. Let $\Sub_{\AFI}(\Gamma)$ denote the set of subgroups of $\Gamma$ that are AFI in $\Gamma$.   
\end{defn}

It is clear that
\begin{equation} \label{AFI_contains}
\overline{\Sub_{\findex}(\Gamma)} \subseteq \Sub_{\AFI}(\Gamma)
\end{equation}
and if $\Gamma$ is finitely presented then the identity map shows that 
\begin{equation} \label{AFI_equal}
\overline{\Sub_{\findex}(\Gamma)} = \Sub_{\AFI}(\Gamma)\text{.}
\end{equation}
The space $\Sub_{\AFI}(\Gamma)$ is closed (and hence compact) in $\Sub(\Gamma)$ \cite[Lemma 2.2]{cornulier2014subgroups}.

\begin{lem} \label[lemma]{afi_trans}
Let $\Gamma$ be a group.
\begin{itemize}
\item[\textup{(i)}] The group $\Gamma$ is residually finite if and only if $\{ 1_{\Gamma}\} \in \overline{\Sub_{\findex}(\Gamma)}$.  
\item[\textup{(ii)}] The group $\Gamma$ is LEF if and only if $\{ 1_{\Gamma}\} \in \Sub_{\AFI}(\Gamma)$.
\end{itemize}
\end{lem}
\begin{proof}
For part \textup{(i)}, suppose first that $\Gamma$ is residually finite. Let $F$ be a finite subset of $\Gamma$ and for every $g \in F \smallsetminus \{1_{\Gamma} \}$ choose a finite-index normal subgroup $N_g \trianglelefteq \Gamma$ such that $g \notin N_g$. Then the subgroup
\begin{equation*}
L= \bigcap_{g\in F\smallsetminus\{1_\Gamma\}}N_g
\end{equation*}
has finite index in $\Gamma$ and satisfies $L \cap F = \{ 1_\Gamma \} \cap F$. Since $F$ was arbitrary, $\{ 1_{\Gamma}\} \in \overline{\Sub_{\findex}(\Gamma)}$. 

Conversely, suppose that $\{ 1_{\Gamma}\} \in \overline{\Sub_{\findex}(\Gamma)}$. Then for any $g \in \Gamma \smallsetminus \{1_{\Gamma} \}$ there is a finite-index subgroup $L$ of $\Gamma$ such that $g \notin L$. By taking the normal core, we can assume $L$ is normal. Thus $\Gamma$ is residually finite.  

Part \textup{(ii)} is stated in the Introduction of \cite{cornulier2014subgroups}. We include the following direct proof. Suppose first that $\Gamma$ is LEF. Let $P$ be a finitely presented group, let $\rho\colon P\to\Gamma$ be a homomorphism, and set $K=\ker(\rho)$. We need to show that
$K\in\overline{\Sub_{\findex}(P)}$. Fix a finite presentation $P=\langle S\mid R\rangle$, and let $\pi \colon \mathbb{F}(S) \twoheadrightarrow P$ be the canonical quotient map. Fix a finite subset
$F \subseteq P$, and, for every $g \in F$, choose a word $w_g \in \mathbb{F}(S)$ such
that $\pi(w_g)=g$. We define $p \colon \mathbb{F}(S) \to \Gamma$ by $p = \rho \circ \pi$.

For a word $w=x_1\ldots x_m$ over $S^{\pm1}$, write $w_{\leq j}=x_1\ldots x_j$ for its prefix of length $j$, where $w_{\leq 0}$ is the empty word. Let $W = R \cup \{w_g: g \in F\}$ and define a finite subset $F_{\Gamma} \subseteq \Gamma$ by 
\begin{equation*}
F_{\Gamma} = p(S^{\pm1}) \cup \bigl\{p(w_{\leq j}) : w \in W,\ 0\leq j\leq |w|\bigr\}\text{.}   
\end{equation*}
Since $\Gamma$ is LEF, there is a finite group $Q$ and a map $\varphi \colon \Gamma \to Q$ such that $\varphi \vert_{F_{\Gamma}}$ is injective and $\varphi(gh)=\varphi(g)\varphi(h)$ whenever $g,h,gh\in F_{\Gamma}$. Since $1_\Gamma \in F_{\Gamma}$, it follows that $\varphi(1_\Gamma)=1_Q$.

Define a homomorphism $\widetilde{\psi} \colon \mathbb{F}(S)\to Q$ by $\widetilde{\psi}(s)=(\varphi \circ p)(s)$ for all $s \in S$. Notice that, for every $s \in S$, $\widetilde{\psi}(s^{-1}) = \widetilde{\psi}(s)^{-1} = (\varphi \circ p)(s)^{-1}=(\varphi \circ p)(s^{-1})$, where the final equality follows from the local multiplicativity of $\varphi$, since $p(s),p(s^{-1}),1_\Gamma \in F_{\Gamma}$. We claim that, for every
$w=x_1\ldots x_m\in W$ and every $0 \leq j\leq m$, we have $\widetilde{\psi}(w_{\leq j})=(\varphi \circ p)(w_{\leq j})$. This follows inductively from $p(w_{\leq j}) = p(w_{\leq j-1})p(x_j)$ since $p(w_{\leq j}), p(w_{\leq j-1}), p(x_j) \in F_{\Gamma}$. In particular, if $r\in R$, then $\pi(r)=1_P$, and hence $\widetilde{\psi}(r)=1_Q$. Thus $\widetilde{\psi}$ descends to a homomorphism $\psi\colon P\to Q$. Moreover, for every $g \in F$ we have $\psi(g)= \widetilde{\psi}(w_g) = (\varphi \circ p)(w_g) = (\varphi \circ \rho)(g)$. Since both $\rho(g)$ and $1_\Gamma$ belong to $F_\Gamma$ and $\varphi \vert_{F_\Gamma}$ is injective, it follows that $g \in \ker(\psi)$ if and only if $g \in K$. Consequently, $\ker(\psi)\cap F= K \cap F$. Since $Q$ is finite, $\ker(\psi)$ is a finite-index subgroup of $P$. Since $F$ was arbitrary, $K\in\overline{\Sub_{\findex}(P)}$. Therefore, $\{1_\Gamma\}$ is AFI in $\Gamma$.  

Conversely, suppose that $\{1_\Gamma\}$ is AFI in $\Gamma$, and let $F \subseteq \Gamma$ be finite. Define the finitely presented group
\begin{equation*}
P_F= \left\langle \{x_g :\ g \in F \} \ \middle|\ \{x_g x_hx_{gh}^{-1} : g,h,gh\in F \} \right\rangle\text{.}
\end{equation*}
Define the homomorphism $\rho \colon P_F \to \Gamma$ by $\rho(x_g)=g$ for all $g \in F$. The finite set $D=\{x_gx_h^{-1} : g,h\in F,\ g\neq h\}$ is disjoint from $\ker(\rho)$ since $\rho(x_gx_h^{-1})=gh^{-1}$. Since $\{1_\Gamma\}$ is AFI in $\Gamma$, $\ker(\rho)$ is the limit of finite-index subgroups of $P_F$. Then there is a finite-index subgroup $L\leq P_F$ such that
$D\cap L=\varnothing$. By taking the normal core, we can assume $L$ is normal in $P_F$. 

Define the map $\theta\colon F\to P_F/L$ by $\theta(g)=x_gL$. If $\theta(g)=\theta(h)$, then $x_gx_h^{-1}\in L$ and since $D\cap L=\varnothing$ this implies $g=h$. Hence, $\theta$ is injective. Moreover, whenever $g,h,gh \in F$ the relator $x_g x_hx_{gh}^{-1}$ gives $\theta(g)\theta(h)=x_gx_hL=x_{gh}L=\theta(gh)$. Extending $\theta$ arbitrarily to a map $\Gamma\to P_F/L$ shows that $\Gamma$ is LEF. 
\end{proof}

Recall that a subgroup $H$ of $\Gamma$ is \emph{separable} in $\Gamma$ if $H$ is equal to the intersection of all finite-index subgroups of $\Gamma$ containing $H$, and if every finitely generated subgroup of $\Gamma$ is separable in $\Gamma$ we say $\Gamma$ is \emph{locally extended residually finite} (LERF). Note that $\Gamma$ being residually finite is equivalent to the trivial subgroup being separable in $\Gamma$.

\begin{lem}
The group $\Gamma$ is LERF if and only if $\overline{\Sub_{\findex}(\Gamma)}= \Sub(\Gamma)$.
\end{lem}
\begin{proof}
Suppose first that $\Gamma$ is LERF. Then every finitely generated subgroup belongs to $\overline{\Sub_{\findex}(\Gamma)}$. Since the finitely generated subgroups are dense in $\Sub(\Gamma)$, it follows that $\overline{\Sub_{\findex}(\Gamma)}= \Sub(\Gamma)$.

Conversely, suppose that $\Sub_{\findex}(\Gamma)$ is dense in $\Sub(\Gamma)$. Let $H \leq \Gamma$ be finitely generated with finite generating set $S$, and let $g\in\Gamma\smallsetminus H$. There exists a finite-index subgroup $L$ of $\Gamma$ such that $L\cap(S\cup\{g\})=H\cap(S\cup\{g\})$. Thus $H\leq L$ and $g\notin L$. Hence $H$ is separable, and therefore $\Gamma$ is LERF.   
\end{proof}

\begin{defn} \label[definition]{def_UAFI}
The group $\Gamma$ is \emph{universally approximately of finite index} (UAFI) if every subgroup of $\Gamma$ is AFI in $\Gamma$, that is, if
\begin{equation*}
\Sub_{\AFI}(\Gamma) = \Sub(\Gamma) \text{.}
\end{equation*}  
\end{defn}

By Equation (\ref{AFI_contains}), every LERF group is UAFI. By Equation (\ref{AFI_equal}), a finitely presented group is LERF if and only if it is UAFI. Cornulier introduced AFI subgroups in order to state the following Proposition.

\begin{propn}[{\cite[Proposition 1.5]{cornulier2014subgroups}}] \label[proposition]{prop_cor_og}
Let $G$ be a group with subgroup $H$, and $B$ a nontrivial group. Consider the restricted permutational wreath product 
\begin{equation*}
    \Gamma = B \wr_{G/H}G \text{.}
\end{equation*}
Then $\Gamma$ is LEF if and only if both $B$ and $G$ are LEF and $H$ is AFI in $G$.
\end{propn}

\begin{propn} \label[proposition]{prop_cor_UAFI}
Let $B$ and $G$ be groups, with $B$ nontrivial. Then the following
conditions are equivalent:
\begin{enumerate}
\item[\textup{(i)}] For every $G$-set $X$, the restricted permutational wreath product $B\wr_X G$ is LEF;
\item[\textup{(ii)}] $B$ is LEF and $G$ is UAFI.
\end{enumerate}
\end{propn}
\begin{proof}
Suppose first that $B\wr_X G$ is LEF for every $G$-set $X$. Let $H\leq G$ and consider the quasi-regular $G$-set $X=G/H$. By \Cref{prop_cor_og}, the group $B$ is LEF and $H$ is AFI in $G$. Since $H\leq G$ was arbitrary, $G$ is UAFI.

Conversely, suppose that $B$ is LEF and $G$ is UAFI. In particular, the trivial subgroup is AFI in $G$, so $G$ is LEF by \Cref{afi_trans}. Let $X$ be a nonempty $G$-set and write it as the disjoint union of its orbits,
\begin{equation*}
X=\bigsqcup_{i\in I}G/H_i \text{.}   
\end{equation*}
Each $H_i$ is AFI in $G$, since $G$ is UAFI. By \cite[Proposition 3.1]{cornulier2014subgroups}, the permutational wreath product $B\wr_X G$ is LEF. If $X$ is empty, then $B\wr_X G\cong G$, which is also LEF.
\end{proof}

Another perspective on AFI subgroups is the notion of LEF actions, defined below, which were introduced by Bradford in \cite{bradford2026controlling}. Following \cite[Section 4]{alekseev2026sofic},  AFI subgroups can be characterised in terms of quasi-regular LEF actions, as seen in the following Proposition.   

\begin{defn}[{\cite[Definition 4.1]{alekseev2026sofic}}] \label[definition]{def_lef_ac}
A group action $\Gamma \curvearrowright_{\alpha} X$ on a set $X$ is a \emph{LEF action} if, for all finite subsets $F \subseteq \Gamma$ and $Z \subseteq X$, there exist a finite group $Q$, a finite set $Y$, an action $Q \curvearrowright_{\beta} Y$ and functions $\rho \colon \Gamma \rightarrow Q$, $\pi \colon Z \rightarrow Y$, with $\pi$ injective, such that:
\begin{itemize}
\item[\textup{(i)}] For all $g,h \in F$, if $gh \in F$ then $\rho(gh)=\rho(g)\rho(h)$;
\item[\textup{(ii)}] If $g \in F$ and $x \in Z$ are such that $\alpha(g)\cdot x \in Z$,
then $\pi(\alpha(g)\cdot x) = \beta(\rho(g)) \cdot \pi(x)$.
\end{itemize}
\end{defn}

\begin{propn} \label[proposition]{prop_lef_ac_UAFI}
Let $\Gamma$ be a group.
\begin{itemize}
\item[\textup{(i)}] A subgroup $H$ of $\Gamma$ is AFI in $\Gamma$ if and only if the quasi-regular action $\Gamma \curvearrowright \Gamma / H$ is a LEF action.
\item[\textup{(ii)}] The group $\Gamma$ is UAFI if and only if all actions of $\Gamma$ on sets are LEF actions.
\end{itemize}
\end{propn}
\begin{proof}
Part \textup{(i)} is \cite[Proposition 4.5]{alekseev2026sofic}. For part \textup{(ii)}, suppose first that all actions of $\Gamma$ on sets are LEF actions. For each subgroup $H\leq\Gamma$, the quasi-regular action $\Gamma \curvearrowright \Gamma / H$ is therefore a LEF action, so part \textup{(i)} implies that $H$ is AFI in $\Gamma$. Thus $\Gamma$ is UAFI.

Conversely, suppose that $\Gamma$ is UAFI, and let $\Gamma \curvearrowright X$ be an action. By \cite[Remark 4.2\textup{(iv)}]{alekseev2026sofic} it is sufficient to consider only transitive actions. For any fixed $x \in X$, the sets $X$ and $\Gamma / \Gamma_x$ are isomorphic as $\Gamma$-sets, so the action $\Gamma \curvearrowright X$  is a LEF action by part \textup{(i)}. Thus all actions of $\Gamma$ on sets are LEF actions.      
\end{proof}

See \cite[Section 4]{alekseev2026sofic} for more properties of LEF actions. It is clear that every subgroup of a LERF group is LERF. The class of UAFI groups is also closed under taking subgroups, which we will now show.

\begin{lem} \label[lemma]{subgroup_closure}
Every subgroup of a UAFI group is UAFI.
\end{lem}
\begin{proof}
Suppose $\Gamma$ is UAFI and $H \leq \Gamma$. Let $K \leq H$, and so $K$ is AFI in $\Gamma$. Let $P$ be a finitely presented group and let $\rho \colon P \to H$ be a homomorphism. Composing $\rho$ with the inclusion $\iota \colon H \hookrightarrow \Gamma$, we obtain $(\iota\circ \rho)^{-1}(K) = \rho^{-1}(K)$. Since $K$ is AFI in $\Gamma$, it follows that $(\iota\circ \rho)^{-1}(K) \in \overline{\Sub_{\findex}(P)}$. Therefore, $\rho^{-1}(K) \in \overline{\Sub_{\findex}(P)}$ and $K$ is AFI in $H$. Since $K\leq H$ was arbitrary, $H$ is UAFI.   
\end{proof}

We can now prove \Cref{main_countable}, stating that every countable amenable UAFI group is $\vf$-locally-permutation-stable.

\begin{proof}[Proof of \Cref{main_countable}]
Let $\Gamma$ be a countable amenable UAFI group.  Enumerate the group $\Gamma=\{g_1,g_2,\ldots\}$ and, for each $n\in\mathbb{N}$, let $\Gamma_n=\langle g_1,\ldots,g_n\rangle$. Then  
\begin{equation*}
\Gamma=\bigcup_{n\in\mathbb{N}}\Gamma_n\text{.} 
\end{equation*}
Each $\Gamma_n$ is amenable, since the subgroup of an amenable group is amenable, and each $\Gamma_n$ is UAFI by \Cref{subgroup_closure}. By \cite[Theorem 5.7]{jw2026}, every finitely generated amenable UAFI group is $\vf$-locally-permuta\-tion-stable. Hence, $\Gamma$ is isomorphic to a direct limit of $\vf$-locally-permutation-stable groups, and is thus $\vf$-locally-permutation-stable by \Cref{direct_lim} with $\constc = 0$.  
\end{proof}

\begin{ex}
There exist countable amenable $\vf$-locally-permutation-stable groups that are not UAFI. For example, for any integer $n \in \mathbb{Z}$ with $\lvert n \rvert \ge 2$, the Baumslag--Solitar group $\mathrm{BS}(1,n)$ is finitely presented, amenable, and permutation-stable \cite[Corollary 8.4 and its proof]{BeckerLubotzkyThom:2019} but not LERF \cite[Theorem 2]{wong1993subgroup}.  
\end{ex}

Since the class of LEF groups is closed under standard restricted wreath products \cite{VershikGordon1998}, it is natural to ask whether the same is true for UAFI and local-permutation-stability. This is not the case, as the following example demonstrates a wreath product of two permutation-stable LERF groups that is not UAFI or $\vf$-locally-permutation-stable.  

\begin{ex}
Recall that for finitely presented groups, LERF is equivalent to UAFI and $\vf$-permutation-stability is equivalent to $\vf$-local-permutation-stability. Every free group is LERF \cite{Hall1949} and trivially permutation-stable. Every finite group is permutation-stable \cite{GlebskyRivera2009} and trivially LERF. Let $\mathbb{F}_2$ be the free group of rank 2 and let $C_2$ be the cyclic group of order 2. The wreath product $\Gamma = \mathbb{F}_2 \wr C_2$ is finitely presented and $\mathbb{F}_2 \times \mathbb{F}_2$ is a finitely presented index-$2$ subgroup of $\Gamma$. The group $\mathbb{F}_2 \times \mathbb{F}_2$ is not LERF \cite{AllenbyGregorac1973} and not $\vf$-permutation-stable \cite[Corollary B]{IOANA2020108729}. Since subgroups of LERF groups are LERF, $\Gamma$ is not LERF. Since finite-index subgroups of $\vf$-permutation-stable groups are $\vf$-permutation-stable \cite[Lemma 3.3]{IOANA2020108729}, $\Gamma$ is not $\vf$-permutation-stable. Since $\Gamma$ is finitely presented, it follows that
$\Gamma$ is neither UAFI nor $\vf$-locally-permutation-stable.     
\end{ex}

We have seen that every LERF group is UAFI. To obtain further examples of UAFI groups, we now prove \Cref{main_dirlim_UAFI}, which states that the class of UAFI groups is closed under direct limits.

\begin{proof}[Proof of \Cref{main_dirlim_UAFI}]
Let $(\Gamma_i,\rho_{i,j})_{i,j\in I}$ be a direct system of UAFI groups with homomorphisms $\rho_{i,j}\colon \Gamma_i \to \Gamma_j$, and let
\begin{equation*}
\Gamma=\varinjlim_{i\in I}\Gamma_i 
\end{equation*}
with canonical homomorphisms $\rho_i \colon \Gamma_i\to\Gamma$. Let $H \leq \Gamma$, let $P= \langle S\mid R\rangle$ be finitely presented, and let $\varphi \colon P \to \Gamma$ be a homomorphism. Since $S = \{ s_1, \ldots , s_n \}$ is finite, there exist an index $j \in I$ and elements $g_1, \ldots , g_n \in \Gamma_j$ such that $\rho_j(g_\ell)= \varphi(s_\ell)$ for all $1 \leq \ell \leq n$. For every relator $r(s_1, \ldots , s_n) \in R$ we have $\rho_j(r(g_1, \ldots , g_n)) = r(\varphi(s_1), \ldots , \varphi(s_n))=1_\Gamma$. Since the set $R$ is finite, there exists $k \geq j$ such that $r( \rho_{j,k}(g_1), \ldots , \rho_{j,k}(g_n))=1_{\Gamma_k}$ for all $r \in R$. We may therefore define a homomorphism $\widetilde{\varphi} \colon P\to\Gamma_k$ by $\widetilde{\varphi}(s_\ell) = \rho_{j,k}(g_\ell)$ for all $1 \leq \ell \leq n$. By construction, $\varphi=\rho_k\circ\widetilde{\varphi}$. Since $\Gamma_k$ is UAFI, the subgroup $\rho_k^{-1}(H)$ is AFI in $\Gamma_k$, and hence $\varphi^{-1}(H) = \widetilde{\varphi}^{-1}(\rho_k^{-1}(H)) \in \overline{\Sub_{\findex}(P)}$. Therefore, $H$ is AFI in $\Gamma$. Since $H\leq\Gamma$ was arbitrary, $\Gamma$ is UAFI.
\end{proof}

We can now prove \Cref{main_UAFI}, stating that every countable group that acts on a tree such that every vertex stabiliser is locally finite is UAFI.

\begin{proof}[Proof of \Cref{main_UAFI}]
Suppose the group $\Gamma$ acts on a tree such that every vertex stabiliser is locally finite. By \Cref{action_dirlim_vf}, $\Gamma$ is isomorphic to a direct limit of virtually free groups. Since free groups are LERF \cite{Hall1949}, and since being LERF is preserved under finite extensions \cite[Lemma 1.1]{Scott1978Subgroups}, virtually free groups are LERF. Therefore, by \Cref{main_dirlim_UAFI}, $\Gamma$ is UAFI. 
\end{proof}

\begin{ex} \label[example]{ex_UAFI}
By \Cref{main_UAFI}, all the groups satisfying \Cref{QbyH}, such as (locally finite)-by-(virtually free) groups, are UAFI. Examples of amenable UAFI groups include (locally finite)-by-(virtually cyclic) groups. The groups described in Examples \ref{wr_ex}, \ref{sym_ex}, and \ref{gl_ex} are UAFI groups. This gives examples of UAFI groups that are not residually finite, and hence not LERF. Letting $V$ be virtually cyclic in those examples gives examples of amenable UAFI groups that are not residually finite.
\end{ex}

\bibliographystyle{amsplain}
\bibliography{references}

\end{document}